\documentclass[reqno,a4paper,11pt]{amsart}
\usepackage{amsmath,amssymb}
\usepackage{mathrsfs,enumerate}
\usepackage[
color,
final
]        
{showkeys}

\usepackage{xcolor}
\definecolor{linkblue}{RGB}{0,65,125}

\usepackage[
  unicode,
  colorlinks=true,
  linkcolor=black,
  citecolor=linkblue,
  urlcolor=linkblue
]{hyperref}
\numberwithin{equation}{section}  
\newtheorem{theorem}{Theorem}[section]  

\newtheorem{corollary}[theorem]{Corollary}
\newtheorem{proposition}[theorem]{Proposition}

\newtheorem{remark}[theorem]{Remark}

\newtheorem{definition}[theorem]{Definition}

\newcommand{\ff}{{\mbox{\boldmath$f$}}}

\newcommand{\ii}{{\mbox{\boldmath$i$}}}

\newcommand{\rr}{{\mbox{\boldmath$r$}}}

\renewcommand{\ss}{{\mbox{\boldmath$s$}}}

\newcommand{\tauV}{{\kern-3pt\tau}}

\newcommand{\mmu}{{\mbox{\boldmath$\mu$}}}

\newcommand{\smmu}{{\mbox{\scriptsize\boldmath$\mu$}}}

\newcommand{\ppi}{{\mbox{\boldmath$\pi$}}}

\newcommand{\eeta}{{\mbox{\boldmath$\eta$}}}
\newcommand{\divgamma}{\operatorname{div}_{\kern-1pt \gamma}}

\newcommand{\R}{\mathbb{R}}

\newcommand{\N}{\mathbb{N}}

\newcommand{\Leb}[1]{{\mathscr L}^{#1}}      

\newcommand{\Probabilities}[1]{\mathscr P(#1)}               
\newcommand{\ProbabilitiesTwo}[1]{\mathscr P_2(#1)}     
\newcommand{\Probabilitiesp}[2]{\mathscr P_{#1}(#2)}     
\newcommand{\nchi}{\raisebox{0.5ex}{$\chi$}}

\newcommand{\cE}{{\ensuremath{\mathcal E}} }              
\newcommand{\Lip}{\mathop{\rm Lip}\nolimits}                  
\newcommand{\Cylsb}[1]{{\rm Cyl}_b^1(#1)}                
\newcommand{\cL}{{\ensuremath{\mathcal L}} }                
\newcommand{\RelativeEntropy}[2]{\mathcal H(#1|#2)}     
\newcommand{\de}{{\mathrm d}}  

\newcommand{\Banach}{{\mathsf B}}
\newcommand{\Hilbert}{{\mathsf H}}
\newcommand{\Product}{{\mathop \Pi}}
\newtheorem*{proposition*}{Proposition}
\title[Closability of log-concave measures]
{Closability of the differential and Rademacher's theorem for log-concave measures in Banach spaces}

\author[L. Ambrosio]{Luigi Ambrosio}
\address{Scuola Normale Superiore, Piazza dei Cavalieri 7, Pisa}
\email{luigi.ambrosio@sns.it}
\author[L. Gennaioli]{Luca Gennaioli}
\address{Scuola Normale Superiore, Piazza dei Cavalieri 7, Pisa}
\email{luca.gennaioli@sns.it}
\author[G. Savar\'e]{Giuseppe Savar\'e}
\address{Bocconi University Department of Decision Sciences and BIDSA}
\email{giuseppe.savare@unibocconi.it}
\author[A. Shaposhnikov]{Alexander Shaposhnikov}\address{}
\email{shal1t7@mail.ru}  
  
\date{}

\begin{document}

\begin{abstract}
In this paper we are concerned 
with non-degenerate log-concave probability measures $\gamma$ in a separable Banach space $\Banach$.
We prove that Lipschitz functions 
are Gateaux differentiable $\gamma$-a.e. and 
we show the $L^p$ closability 
of the $\Banach^*$-valued Gateaux differential for every $p\in [1,\infty)$.
As a consequence,  the 
$p$-gradient forms $\cE_{p,\gamma}$ associated to $\gamma$ 
coincide with their $L^1(\Banach,\gamma)$ relaxation on Lipschitz functions
(in particular on $C^1$ and smooth cylindrical functions).

Our proofs rely on $L^\infty$ bounds for displacement interpolations,
and do not require the existence of directions of quasi-invariance.
%
In addition, we provide an example of a (non-degenerate, compactly supported) log-concave measure $\nu$ 
on a Hilbert space $\Hilbert$ 
which is singular with respect to all translates by $h\in\Hilbert\setminus\{0\}$ and for which every 
directional quadratic form
$f\mapsto \int |\partial_h f|^2\,
\de\nu$
fails to be closable in $L^2(\Hilbert,\nu)$.


When $\Banach$ is a Hilbert space and $p=2$,
we obtain a short and complete proof of the closability of the Dirichlet form stated by
\cite{ASZ09}, filling a gap in its original 
argument.  

Finally, in view of the articles \cite{AGS14}
and \cite{AGS14_R} which appeared after \cite{ASZ09}, we detail several properties of the heat flow associated to the Cheeger 
relaxation of
$\cE_{2,\gamma}$, in Banach and (with stronger contractivity properties) Hilbert ambient spaces.


\end{abstract}

\maketitle

\tableofcontents

\section{Introduction}
Let $\gamma$ be a 
non-degenerate log-concave probability measure 
on a separable Banach space $(\Banach,\|\cdot\|)$, i.e.~it satisfies
\begin{equation}
    \label{eq:log-concave}
    \gamma\big((1-t)A_0+tA_1\big)\ge \gamma(A_0)^{1-t}\,\gamma(A_1)^t
    \quad\text{for all open subsets $A_0,A_1\subseteq \Banach$
    and $t\in (0,1),$}
\end{equation}
and its support is not contained in a proper closed affine subspace of $\Banach$.
The aim of this paper is twofold: 
we first prove a Rademacher-type theorem, 
stating that every Lipschitz map
$f:\Banach \to \R$ is Gateaux differentiable $\gamma$-a.e.~in $\Banach$. 

Second, we show that the (Gateaux) differential
$f\mapsto Df$ defined on Lipschitz functions
(and thus, in particular, on $C^1$ or 
smooth cylindrical functions with bounded differential)
is closable as an operator from 
$L^p(\Banach,\gamma)$ to 
$L^p_{w^*}(\Banach,\gamma;\Banach^*)$ 
(see 
\eqref{eq:Edwards}), for every $p\in [1,\infty)$.

For non-degenerate Gaussian measures both properties are classical:
Gateaux differentiability a.e.~follows from
the theorems of Aronszajn \cite{Aronszajn76}
and Phelps \cite{phelps1978gaussian-6b9}
(see also \cite{Csornyei99}).
Closability follows from integration by parts
along directions of the Cameron-Martin space 
(see, e.g., \cite{Bogachev98}).
The argument relies on the existence 
of a dense subspace of constant vector fields
whose 
$\gamma$-divergence (see Definition \ref{def:qdiv}) is in $L^q(\Banach,\gamma)$ for every $q<\infty$.

By contrast, in Section \ref{sec:badgamma} 
we will exhibit a 
compactly supported non-degenerate 
log-concave measure $\nu$ 
on a separable Hilbert space $\Hilbert$ 
such that the shifted measures
$(\cdot+h)_\sharp\nu$ are singular with respect to $\nu$ for every $h\neq 0$,
solving an open question in \cite[end of Section 4.3]{Bogachev}.
In addition, all the directional quadratic forms
$f\mapsto \int_\Hilbert |\partial_h f|^2\,
\de\nu$
fail to be closable in $L^2(\Hilbert,\nu)$,
so that the traditional techniques to prove closability based on factorization on constant directions are not available. 
In particular, no non-zero constant vector field has $\nu$-divergence in $L^q(\Hilbert,\nu)$.
We also prove that any measure $\nu$ with this property is orthogonal to any Gaussian measure.

To overcome this difficulty, we adopt a different viewpoint  based on displacement interpolation.
Since $\gamma$ is log-concave, 
any two probability measures with bounded density
with respect to $\gamma$ can be connected by a Wasserstein geodesic
concentrated on segments, along which the densities remain uniformly
bounded (Theorem~\ref{thm:CDp-Banach}). 
These interpolations are sufficiently rich 
and avoid the use of 
translations along Cameron-Martin directions in the Gaussian case.

When $\Banach$ is a Hilbert space and $p=2$, closability of the differential operator 
is equivalent to 
the closability of 
the gradient quadratic form $\cE_{2,\gamma}$ associated to $\gamma$. 
This property was stated in 
\cite{ASZ09} 
(see also the
first author's survey \cite{A_ICM_2018}), but 
 the fourth author pointed out a gap in the proof of Lemma~A1 therein, on which the argument relies.
The present paper 
provides a complete and considerably simpler proof.
Moreover, the approach of
\cite{ASZ09}, based on the Wasserstein gradient flow of the relative
entropy, is intrinsically Hilbertian, 
whereas our 
argument applies to every separable Banach space
and every exponent $p$. The main results of \cite{ASZ09} are not
affected; we discuss the necessary minor corrections after
Corollary~\ref{cor:closability-formp}. 

%
%

\medskip

Let us now explain our main results in more detail.
%
%
%
For $\gamma\in\Probabilities{\Banach}$ log-concave, we denote its support by $K(\gamma)$, which is easily seen to be a closed
convex set. Our first result deals with the geometry of 
$K(\gamma)$, when $\gamma$ is non degenerate
(a reduction to this 
case is always possible, by taking the closure of the span of
$K(\gamma)-x$ for some $x\in K(\gamma)$). We prove that 
for $\gamma$-a.e.~$x\in\Banach$
one can identify a dense 
vector space $V(x)\subset \Banach$ such that $x$ is in the (relative) interior of all the 
segments $K(\gamma)\cap 
\{x+tv:t\in \R\}$, $v\in V(x)$. 

In order to state this result, for $x\in K(\gamma)$ let us
denote by $C(x)$ the positive cone generated by directions $y-x$ with $y\in K(\gamma)$, namely
$$
C(x)=\bigcup_{y\in K(\gamma)}\R_+(y-x).
$$
Notice that, unlike $K(\gamma)$, $C(x)$ is not necessarily closed.
We also denote by $D_q(\divgamma)$
the class of vector fields $b\in L^q(\Banach,\gamma;\Banach)$
whose distributional divergence $\divgamma b$
belongs to $L^q(\Banach,\gamma)$, see Definition~\ref{def:qdiv}.

\begin{theorem}\label{thm:tangent_cone}
Assume that $\gamma\in\Probabilities{\Banach}$ is log-concave and non-degenerate. Then the vector space 
\begin{equation}\label{eq:vgamma}
C(x)\cap -C(x)\qquad\text{is dense for $\gamma$-a.e. $x\in\Banach$}.
\end{equation}
In addition, the vector space
$D_\infty(\divgamma)$
is dense in $L^q(\Banach,\gamma;\Banach)$ for all $q\in [1,\infty)$.
\end{theorem}

Notice that points where \eqref{eq:vgamma} holds could be thought of as 
a sort of measure-theoretic interior of $K(\gamma)$. The idea underlying the proof is that for transport plans with bounded interpolated densities, almost every point is in the interior of some transport ray,
see for instance Corollary~1.4 of \cite{Rajala_Sturm}.
%
%

\begin{remark}
{\rm As we have already mentioned, the main ingredient in all our proofs, where log-concavity comes into play,
is the existence of $L^\infty$ bounds on interpolations induced by the Optimal Transport problem. An inspection of the proof actually shows that (e.g. for $L^p$ closability of differentials, see Theorem~\ref{thm:closability-Banach} below), a uniform $L^{p'}$ bound would be enough (even just on a neighbourhood of $0$, if
$\mu_0$ has a density in $L^q$). However, we do not have specific 
infinite-dimensional examples where this property holds and the uniform bound does not.

}\end{remark}

Thanks to this symmetry result, it makes sense to speak
of Gateaux differentiability for Lipschitz functions 
$f:K(\gamma)\to\R$, as $f$ can always be extended to a globally
defined Lipschitz function. The differential at $x$ is uniquely determined
by its action on vectors in the dense subspace $C(x)\cap -C(x)$ and is independent of the extension. 
Our next result, then, is a Rademacher-type theorem in the log-concave setting. The literature on Rademacher-type theorems, in both the finite-dimensional and the infinite-dimensional cases, is rich (see also \cite{PZ01}, the references therein and Appendix~\ref{sec:Preiss}), with recent developments as for instance \cite{AM16}, which gives a full characterization in finite dimensions
in terms of the $\mu$-differentiability bundle (see the discussion in
Section~\ref{sec:bundle}).

\begin{theorem}[Rademacher]\label{thm:Rademacher}
Assume that $\gamma\in\Probabilities{\Banach}$ is log-concave and non-degenerate. Then any $f\in\Lip(\Banach)$ is Gateaux differentiable at $\gamma$-a.e. $x\in\Banach$ and for all $p\in [1,\infty)$ its differential $Df\in L^p_{w^*}(\Banach,\gamma;\Banach^*)$ 
(see the definition in Section~\ref{subsec:notation})
satisfies
\begin{equation}\label{eq:dimarino}
\int_\Banach\langle Df,b\rangle\,\de\gamma=-
\int_\Banach f \operatorname{div}_{\kern-1pt\gamma} b\,\de\gamma
\end{equation}
for any vector field $b\in L^q(\Banach,\gamma;\Banach)$
with $\divgamma  b\in L^q(\Banach,\gamma)$, $q=p/(p-1)$.
\end{theorem}

The idea of studying Sobolev spaces $W^{1,p}$ and the tangent bundle $T_\mu$ with respect to a general measure $\mu$, using the duality with vector fields having distributional divergence in $L^p$,  goes back to \cite{BBS97}, where the authors study the case of $(\R^n,{\rm d}_{\rm eucl.},\mu)$, having in mind applications to relaxation of integral functionals. The case of general metric measure spaces $(X,{\rm d},\mu)$ was first treated in the unpublished work \cite{DM14}, where the author introduced derivations via integration by parts, inspired by the work of Weaver \cite{W00}, and showed full consistency with the other points of view, based either on approximation by Lipschitz functions (see in particular Appendix~\ref{sec:ch}) or upper gradients. A reference paper for all these recent developments of the theory of Sobolev spaces in metric measure spaces is \cite{Am_Ik_Lu_Pa}.

In view of the proof of the representation result of Corollary~\ref{cor:closability-formp} 
below, it will be convenient to discuss the closure of the operator
$Df$ also with respect to weak$^*$ topologies (while, thanks to
Mazur's lemma, closures with respect to strong and weak topologies are equivalent). We recall the canonical isomorphism 
(see, for instance, Theorem 8.20.3 of \cite{E95} for $p\in(1,\infty)$ and Theorem 8.18.2(2) of \cite{E95} for $p=1$)
\begin{equation}\label{eq:Edwards}
L^p_{w^*}(\Banach,\gamma;\Banach^*)=\bigl(L^q(\Banach,\gamma;\Banach)\bigr)^*
\end{equation}
for $p\in [1,\infty)$, with dual exponent $q=p/(p-1)\in (1,\infty]$, induced by
fiberwise duality, namely
$$
\langle L,b\rangle=\int_\Banach\langle L(x),b(x)\rangle\,\de\gamma(x).
$$
In the case where $\Banach$ is reflexive, the weak topology of $L^p(\Banach,\gamma;\Banach^*)$ can be used as it corresponds
to the topology $w^*$ considered above.

\begin{theorem}[Closability of $Df$ in $\Lip(\Banach)$]
\label{thm:closability-Banach}
Let $\gamma\in\Probabilities{\Banach}$ be log-concave and non-degenerate.
The differential operator $\Lip(\Banach)\ni f\mapsto Df$ is closable
with respect to the following convergences:
\begin{itemize}
\item[(1)] for $p\in [1,\infty]$, $f_h\to f$ in $L^1(\Banach,\gamma)$
and $(Df_h)$ Cauchy in $L^p_{w^*}(\Banach,\gamma;\Banach^*)$
implies $Df_h\to Df$ in $L^p_{w^*}(\Banach,\gamma;\Banach^*)$.
\item[(2)] for $p\in(1,\infty]$, $f_h\to f$ in $L^1(\Banach,\gamma)$
and $(Df_h)$ bounded in $L^p_{w^*}(\Banach,\gamma;\Banach^*)$
implies $Df_h\to Df$ weakly-star in $L^p_{w^*}(\Banach,\gamma;\Banach^*)$.
\end{itemize}
\end{theorem}

These closability and Rademacher-type results
have an immediate consequence at the level of the representation of relaxed $p$-gradient forms,
initially defined in the ``nicer'' class of Lipschitz functions. Henceforth, for $p\in (1,\infty)$ we set
\begin{equation}\label{eq:def_cEp}
\cE_{p,\gamma}(f):=\frac 1p\int_\Banach 
\|Df(x)\|_*^p\,\de\gamma(x),\qquad f\in \Lip(\Banach).
\end{equation}
\begin{equation}\label{eq:def_bcEp}
\bar{\cE}_{p,\gamma}(f):=
\inf\left\{\liminf_{h\to\infty}\cE_{p,\gamma}(f_h):\ f_h\in 
\Lip(\Banach),\,\,f_h\to f\,\,\text{in $L^1(\Banach,\gamma)$}\right\}.
\end{equation}
When $\Banach$ is a Hilbert space, 
 $\bar{\cE}_{2,\gamma}$, being the relaxation
of the quadratic form $\cE_{2,\gamma}$, is clearly a quadratic form (see for instance Chapter 11 in \cite{DalMaso}). For completeness of our presentation, the heat flow associated to
$\bar{\cE}_{2,\gamma}$ (linear in the Hilbertian case) 
will be discussed in detail in Section~\ref{sec:Banach} and Section~\ref{sec:Hilbert}.

\begin{corollary} \label{cor:closability-formp}
Let $p\in (1,\infty)$ and let $\gamma\in\Probabilities{\Banach}$ be log-concave and non-degenerate.
Then
\begin{equation}
        \label{eq:E=barE}
        \bar{\cE}_{p,\gamma}(f)=
        \cE_{p,\gamma}(f)
        \qquad\text{for every $f\in\Lip(\Banach)$.}
\end{equation}
\end{corollary}

We now detail all the necessary corrections to \cite{ASZ09}, taking also into account Theorem~\ref{thm:closability-Banach} and 
Corollary~\ref{cor:closability-formp} proven in this paper.  The main theorem of \cite{ASZ09}, namely Theorem~1.2 therein 
(the paper uses the same notation $\cE$ for both $\cE_{2,\gamma}$ and for the closure of
$\cE_{2,\gamma}$, starting from cylindrical functions) is correct. In more detail, the first six sections, which do not involve closability, require no correction. 
Indeed, they deal with finite-dimensional results and with the existence of the Wasserstein ${\rm EVI}$ semigroup, in this paper denoted by $P_t^*$
(see Section~\ref{sec:Hilbert}). In Section 7 of \cite{ASZ09}, the proof of Theorem~7.1 is not correct, due to a gap in the proof of Lemma A.1, but the statement
 is true, thanks to the much more general Theorem~\ref{thm:closability-Banach} of this paper. In addition, even
 the claimed identity of Lemma A.1, namely
 $$
|D^-\RelativeEntropy{\cdot}{\gamma}|_{W_2}^2(\rho\gamma)=8\cE_{2,\gamma}(\sqrt{\rho})
$$
for $\rho\in C^1(\Hilbert)$ cylindrical (used in Theorem~7.1 to prove closability) holds, see Theorem~\ref{thm:stable}(ii) in Section~\ref{sec:Hilbert}.
 The results of Section 8, dealing with the Markov process and where 
 the Wasserstein ${\rm EVI}$ semigroup plays a major role, are correct.

The paper is structured as follows: after a section on notation and preliminary concepts, in Proposition~\ref{prop:fields} we illustrate the basic
construction of good velocity fields, assuming good $L^q$ bounds on interpolated measures and in Theorem~\ref{thm:CDp-Banach} we secure the existence of these
bounds, even with $q=\infty$, under the log-concavity assumption. Section~\ref{sec:main} contains the proof of all our main results, while Section~\ref{sec:badgamma} provides the example
of a non-degenerate log-concave measure $\nu$ for which directional closability fails. 

Section~\ref{sec:bundle}, Section~\ref{sec:Banach} and Section~\ref{sec:Hilbert} do not play a role in the proof of the main
results of the paper and are included for completeness, with pointers
to related literature.

In Section~\ref{sec:bundle}, essentially following \cite{Pasqualetto_Rajala}, we discuss several properties of the measure-theoretic tangent bundle, making connections
with closability. Section~\ref{sec:Banach} and Section~\ref{sec:Hilbert} provide information on the $L^2$ gradient flow of $\bar{\cE}_{2,\gamma}$, building respectively
on \cite{AGS14} and \cite{AGS14_R,AGS15}. In particular, in the Hilbertian setting, not only $\cE_{2,\gamma}$ is closable, but $\bar{\cE}_{2,\gamma}$ is 
non-degenerate in a quantitative form: the intrinsic distance associated
to $\bar{\cE}_{2,\gamma}$ coincides with the distance of the ambient space. 

Appendix~\ref{sec:displacement} provides a detailed proof of the finite-dimensional estimates on interpolations, while Appendix~\ref{sec:Preiss} provides a different proof of the Rademacher theorem, still based on Theorem~\ref{thm:tangent_cone} but building on 
the ideal of negligible sets $\tilde{\mathcal A}$ of Preiss and Zaj\'i\v{c}ek
\cite{PZ01} and on the relation between bounded interpolations and porosity. We will show 
that
every set in the class $\tilde{\mathcal A}$ is $\gamma$-negligible for every non-degenerate log-concave
measure $\gamma$. The class $\tilde{\mathcal A}$ is
contained in the class of Gaussian null sets \cite{Aronszajn76,Csornyei99}.
However, this proof does not provide directly
\eqref{eq:dimarino}, which turns out to be crucial to establish the closure property for general separable Banach spaces and weak topologies on differentials (when one assumes also reflexivity of $\Banach$, the problem reduces to the simpler one of stability under strong topologies). Finally,  Appendix~\ref{sec:ch} provides the necessary
bridge with the theory developed in the more general class of metric measure spaces $(X,d,\mu)$.


\medskip

\noindent{\bf Acknowledgements.} L.A. acknowledges support by the Balzan Prize 2019. L.G. acknowledges the support of Centro di Ricerca Matematica Ennio De Giorgi.
G.S.\ has been partially supported by funding from the European
Research Council (ERC) under the European Union's Horizon Europe
research and innovation programme (grant agreement No.\ 101200514,
project acronym OPTiMiSE).
Views and opinions expressed are however
those of the author(s) only and do not necessarily reflect those of the European Union or the European Research Council Executive Agency. Neither the European Union nor the granting authority can be held
responsible for them.

\section{Notation and preliminary results}

\subsection{Metric space notation and spaces of vector valued functions} 
\label{subsec:notation}
If $(X,d)$ is a metric space and $f:X\to\R$, the {\it metric slope} $|Df|_d(x)$ is defined as
\begin{equation}\label{def:slope}
|Df|_d(x):=\limsup_{y\to x}\frac{|f(x)-f(y)|}{d(x,y)}
\end{equation}
(and $0$ at isolated points).
In particular, if $(X,d)$ is induced by a Banach space $\Banach$ and $f$ is Fr\'echet differentiable at $x$, 
then $|Df|_d(x)=\|Df(x)\|_*$, where $Df(x)\in\Banach^*$.

For functions $f:X\to\R\cup\{+\infty\}$, it will also be convenient to define the {\it descending metric slope} $|D^-f|_d(x)$, at any $x$ with
$f(x)<\infty$,  by
\begin{equation}\label{def:dslope}
|D^-f|_d(x):=\limsup_{y\to x}\frac{[f(x)-f(y)]^+}{d(x,y)}.
\end{equation}

We denote by $C^1(\Banach)$ the vector space of Fr\'echet differentiable
maps $f$ with $Df\in C(\Banach;\Banach^*)$. 

In the separable Banach space $(\Banach,\|\cdot\|)$, for
$(E,\|\cdot\|_E)$ Banach space,
we denote by $L^p(\Banach,\gamma;E)$, $p\in [1,\infty]$,
the usual Bochner-Lebesgue space of (equivalence classes of) 
$E$-valued strongly measurable maps
$\ff:\Banach\to E$
with $\|\ff\|_E\in L^p(\Banach,\gamma)$. In the case $E=\Banach^*$
we will typically consider the space $L^p_{w^*}(\Banach,\gamma;\Banach^*)$ of all
weakly$^*$-measurable maps $\ff$ 
with $\|\ff\|_{*}\in L^p(\Banach,\gamma).$
Since $\Banach$ is separable, 
$\|\ff\|_{*}$ is the supremum of countably many 
measurable functions, so that the 
integrability condition makes sense.
If $\ff$ is essentially valued in a separable subspace
of $\Banach^*$ then the two notions coincide, see for instance
\cite{E95}.

\subsection{Optimal Transport and vector fields}
In a metric space $(X,d)$, for $p\geq 1$,
we use standard notation for the spaces $\Probabilities{X}$ of Borel probability measures, the subspace $\Probabilitiesp{p}{X}$ of probability measures with finite $p$-th moment
and for the Wasserstein distance $W_p$ in $\Probabilitiesp{p}{X}$, denoting by $\Gamma(\mu_0,\mu_1)\subseteq\Probabilities{X\times X}$ the class of
admissible plans $\boldsymbol\ppi$ (namely
$p^1_\sharp\ppi=\mu_0$, $p^2_\sharp\ppi=\mu_1$, 
$p^i$ being the canonical
coordinate projections)
and by $\Gamma_{p,o}(\mu_0,\mu_1)$ the class of optimal plans. 

If $(X,d)$ is a complete, separable geodesic space, any constant-speed geodesic $(\mu_t)_{0\leq t\leq 1}$ with respect to $W_p$ can be lifted, possibly non-uniquely, to an optimal geodesic plan $\boldsymbol \mmu\in\Probabilities{C([0,1];X)}$, namely a probability measure supported on constant-speed geodesics $\eta:[0,1]\to X$
and satisfying $\ppi:=(e_0,e_1)_\#\boldsymbol\mmu\in\Gamma_{p,o}(\mu_0,\mu_1)$. Conversely, any such $\mmu$ induces a constant-speed geodesic via the formula $\mu_t=(e_t)_\sharp\boldsymbol \mmu$, $e_t:C([0,1];X)\to X$
being the evaluation map at time $t$, $e_t(\eta)=\eta(t)$.
We call $\mu_t$ the {\it interpolated geodesic measures} induced by $\boldsymbol\mmu$ and call the measure
\begin{equation}
\bar{\boldsymbol\mmu}:=\int_0^1\mu_t\,\de t
\end{equation}
{\it averaged measure}. The averaged measure can be equivalently represented as the image through the map $(\eta,t)\mapsto\eta(t)$
of $\boldsymbol\mmu\times\Leb{1}\vert_{[0,1]}$.

When the metric space is a separable Banach space $(\Banach,\|\cdot\|)$, the correspondence
between optimal plans and optimal geodesic plans is a bijection only when
the norm is strictly convex, as a constant-speed geodesic is uniquely
determined by its initial and final points, but we will see in
Theorem~\ref{thm:CDp-Banach} that affine geodesics (namely, the ones uniquely determined by the initial and final points) and the induced interpolated measures play a distinguished role.

\begin{definition}[$\gamma$-divergence of vector fields]\label{def:qdiv}
For $q\in [1,\infty]$ we define $D_q(\divgamma )\subseteq L^q(\Banach,\gamma;\Banach)$ as the set of $q$-integrable vector fields $v$ for which there exists an $L^q(\Banach,\gamma)$ function, which we denote by $\divgamma  v$ and we call $\gamma$-\emph{divergence} of $v$, such that 
\begin{equation}
    \label{eq:gamma_div}
    \int_\Banach\langle Df,v\rangle\,\de\gamma=-\int_\Banach f\divgamma  v\,\de\gamma,
\end{equation}
for all $f\in C^1(\Banach)\cap{\rm Lip}_b(\Banach)$.
\end{definition}

\begin{remark}{\rm 
    Observe that the integrals above are well defined since $(\Banach,\gamma)$ is a finite measure space (hence $L^\infty(\Banach,\gamma)$ embeds continuously in $L^p(\Banach,\gamma)$ for all $p\geq 1$). Moreover, by the density of $C^1(\Banach)\cap{\rm Lip}_b(\Banach)$ into $L^p(\Banach,\gamma)$, it is easily seen that the function $\divgamma  v$ is well-defined. }
\end{remark}

In the following proposition we recall a canonical construction 
\eqref{eq:goodv} of vector fields $b$ induced by plans,
considering for simplicity only the case when all measures $\mu_t$ satisfy a uniform $L^q$ bound with respect to a reference measure $\gamma$.
It corresponds to the integration of the tangent vector fields to the curves induced by $\boldsymbol\mmu$: indeed, an equivalent representation of \eqref{eq:goodv} based on the area formula for absolutely continuous maps $\gamma:[0,1]\to\Banach$, that will not be used in this paper, is
$$
b_{\boldsymbol\smmu}\gamma=\int_{C([0,1];\Banach)}\int_{\eta([0,1])}
\sum_{\{t:\ \eta(t)=x\}}\eta'(t)\,\de {\mathscr H}^1(x)\,\de\mmu(\eta).
$$

\begin{proposition} \label{prop:fields} Let $(\Banach,\|\cdot\|)$ be a separable Banach space, $q\in [1,\infty]$ and $\gamma\in\Probabilities{\Banach}$. Let 
$\mu_0,\,\mu_1\in\Probabilities{\Banach}$ and let  $\mu_t$, $0\leq t\leq 1$ be interpolated measures induced by
$\boldsymbol\mmu\in\Probabilities{C([0,1];\Banach)}$, concentrated
on curves $\eta:[0,1]\to\Banach$ that are absolutely continuous and $\Leb{1}$-a.e. differentiable in $(0,1)$. 

Assume that
$\mu_t$ have densities $\rho_t$ with uniformly
bounded  $L^q(\Banach,\gamma)$ norm for $0\leq t\leq \bar t$. For given $\bar{t}\in [0,1]$, we can define
\begin{equation}\label{eq:goodv}
    b_{\boldsymbol\smmu}(z):=\rho(z)\int_{C([0,1];\Banach)\times [0,1]}\chi_{(0,\bar t)}(t)\eta'(t)\,\de\boldsymbol\mmu_z(\eta,t),
\end{equation}
where the integral is understood in the sense of Bochner (since $\Banach$ is separable) and $(\boldsymbol\mmu_z)_{z\in\Banach}$ is the disintegration of the product measure $\boldsymbol\mmu\otimes\mathscr L^1_{|[0,1]}$ with respect to the evaluation map $e:C([0,1];\Banach)\times[0,1]\to\Banach$, $e(\eta,t):=\eta(t)$ (having law
$\bar{\boldsymbol\mmu}=\int_0^1\mu_t\,\de t=\rho\gamma$). 

Then, the following properties hold:
\begin{itemize}
\item[(a)] $\int_\Banach\|b_{\boldsymbol\smmu}\|\,\de\gamma\leq
\int_{C([0,1];\Banach)} \int_0^{\bar t}|\eta'(t)|\,\de t\,\de\mmu(\eta)$; in addition, $\|b_{\boldsymbol\smmu}\|\in L^q(\Banach,\gamma)$
if $\mmu$ is supported on equi-Lipschitz curves;
\item[(b)] $\divgamma  b_{\boldsymbol\smmu}=\rho_0-\rho_{\bar t}$;
\item[(c)] if $\rho_t$ are equi-integrable in a neighbourhood of $t=0$
(in particular this holds if $q>1$) and $\gamma\ll\mu_0$, then $\gamma\ll\bar{\mmu}$;
\item[(d)] if $\mmu$ is supported on affine curves, then 
$$
\int_{\Banach}\langle\Phi(z),b_{\boldsymbol\smmu}(z)\rangle\,\de\gamma(z)=
\int_0^{\bar t}\int_{C([0,1];\Banach)}\langle\Phi(\eta(t)),\eta(1)-\eta(0)\rangle\,\de\mmu(\eta)\,\de t
$$
for all $\Phi\in L^p_{w^*}(\Banach,\gamma;\Banach^*)$, with
$p=q/(q-1)$.
\end{itemize}
\end{proposition}
\begin{proof} (a) The $L^1$ estimate simply follows by integration,
taking into account that $e_\#\boldsymbol\mmu\otimes\Leb{1}_{|[0,1]}=\bar{\boldsymbol\mmu}$, while the $L^q$ integrability follows from
the $L^q$ integrability of $\rho$ when the velocities are uniformly bounded.

(b) For $\varphi\in C^1(\Banach)$ bounded, we have
\begin{equation*}
    \int_\Banach \langle D\varphi, b_{\boldsymbol\smmu}\rangle\,\de\gamma = \int_{C([0,1];\Banach)\times (0,\bar t)} \langle D\varphi(\eta(t)),\eta^\prime(t)\rangle\,\de t\,\de\boldsymbol\mmu(\gamma)=
    \int_{C([0,1];\Banach)}(\varphi(\eta(\bar t))-\varphi(\eta(0)))\,\de\boldsymbol\mmu(\gamma).
\end{equation*}
 
(c) Suppose that a Borel set $A\subseteq\Banach$
satisfies $\bar{\boldsymbol\mmu}(A)=0$. 
Then $\mu_t(A)=0$ for $\Leb{1}$-a.e. $t\in (0,1)$.
Since $\mu_t\to \mu_0=\gamma$ narrowly as $t\downarrow0$, 
the uniform $L^q$ bound close to $t=0$ also grants, thanks to the Vitali-Hahn-Saks theorem, that 
$\mu_t\to\mu_0$ for the setwise convergence,
so that $\mu_0(A)=0$. Since $\gamma\ll\mu_0$, $\gamma(A)=0$ as well. This proves
that $\gamma\ll \bar{\boldsymbol\mmu}$.

(d) The proof is elementary, taking into account that $\eta'(t)=\eta(1)-\eta(0)$ does not depend on $t$.
\end{proof}


\subsection{Log-concave measures and the \texorpdfstring{${\rm CD}(0,\infty)$}{infinity} property}

Let $(\Banach,\|\cdot\|)$ be a separable Banach space.
We say that $\gamma\in\Probabilities{\Banach}$ is log-concave (log-concave measures are also called {\it convex}, see for instance \cite{Bogachev}) if 
$$
\ln \gamma\bigl((1-t)A+tB\bigr)\geq (1-t)\ln\gamma(A)+t\ln\gamma(B)\qquad\forall t\in (0,1)
$$
for any pair of open sets $A,\,B\subseteq \Banach$. By applying this property to balls, we obtain that the support of a log-concave measure is a closed convex set, that we 
denote by $K(\gamma)$. A log-concave measure $\gamma\in\Probabilities{\Banach}$ is said to be non-degenerate if for all $x\in K(\gamma)$ the closure of the span of $K(\gamma)-x$ coincides
with $\Banach$. This rules out Dirac masses and it is easily seen that
the linear projection of a non-degenerate log-concave measure is still log-concave and non-degenerate.

In finite-dimensional spaces $\R^d$, non degenerate log-concave measures
can be represented in the form $e^{-V}\Leb{d}$, with $V$ convex (see for instance Section~9.4.1 of \cite{ASZ09}).
 
Recall that log-concave measures $\gamma$ belong to 
$\Probabilitiesp p{\Banach}$ for every $p\in [1,\infty)$, thanks to Borell's integrability property
\begin{equation}\label{eq:Borell}
\int_\Banach e^{\epsilon |x|}\,\de\gamma(x)<\infty\qquad\text{for some $\epsilon=\epsilon(\gamma)>0$}.
\end{equation}

The Relative Entropy functional $\RelativeEntropy{\cdot}{\gamma}:\Probabilities{\Banach}\to [0,\infty]$ (also called
Kullback-Leibler divergence) is defined by
\begin{equation}
\RelativeEntropy{\mu}{\gamma}:=
\begin{cases}
\displaystyle \int_\Banach\rho\ln\rho \,\de\gamma &\text{if $\mu=\rho\gamma\ll\gamma$};\cr
\infty &\text{otherwise.}
\end{cases}
\end{equation}
Notice that for log-concave and non-degenerate measures $\gamma=\exp(-V)\Leb{d}\in\Probabilities{\R^d}$ the functional reduces
to $\int_{\R^d}\bigl(\rho\ln\rho+\rho V\bigr)\,\de x$ for $\mu=\rho\Leb{d}$.

When $\Banach$ has \emph{finite dimension},
the metric measure space $(\Banach,\|\cdot\|,\gamma)$ fits into the class of metric measure spaces satisfying the so-called
${\rm CD}(0,\infty)$ condition, namely for any $\mu_0,\,\mu_1\in\ProbabilitiesTwo{\Banach}$ there exists a constant-speed geodesic
$\mu_t$ in $\ProbabilitiesTwo{\Banach}$ satisfying
\begin{equation}\label{eq:cd0infty}
\RelativeEntropy{\mu_t}{\gamma}\leq (1-t) \RelativeEntropy{\mu_0}{\gamma}+t\RelativeEntropy{\mu_1}{\gamma}
\qquad\forall t\in [0,1].
\end{equation}
When $\|\cdot\|$ is a smooth norm, this result is a particular case of 
the Finsler setting of  \cite{Ohta09} and can be extended also 
to geodesics in $\Probabilitiesp p\Banach$
by \cite{Kell17,ACMC21}.
We present a direct proof for arbitrary norms
in Appendix A, by adapting the argument of 
Section~9.4.1 of \cite{AGS}.

When $\Banach$ has infinite dimension, 
the ${\rm CD}(0,\infty)$ property of  $(\Banach,\|\cdot\|,\gamma)$ can be achieved 
by finite-dimensional approximation. Since we have not
found a proof in the literature, we provide here
a detailed proof of \eqref{eq:cd0infty}, together with the crucial $L^\infty$ bound on interpolations that we use in the proof of all
our results. Notice that \eqref{eq:specific} provides 
particularly relevant
information in Banach spaces whose norm is not strictly convex:
the optimal geodesic plan $\boldsymbol\mmu$ providing good interpolations is indeed 
the one concentrated on affine (and, in particular, differentiable) geodesics induced by $\ppi$. We mention that the following Theorem connects with \cite[Theorem 1.3]{R12}, where the author obtains existence of nice optimal plans concentrated on constant-speed geodesics on ${\rm CD}(K,\infty)$ spaces. However for our applications we need plans which concentrate on \emph{straight} geodesics. We also point out that (conversely) given a separable Banach space $\Banach$ such that $(\Banach,\|\cdot\|_\Banach,\gamma)$ satisfies the ${\rm CD}(0,\infty)$ property, one always has that $\gamma$ is a log-concave measure (see \cite[Lemma 9.4.7]{AGS} where the authors work in the Hilbertian setting, even though for this specific implication such assumption can be dropped).

\begin{theorem}
    \label{thm:CDp-Banach}
    Let $\Banach$ be a separable Banach space, $\gamma\in\Probabilities{\Banach}$ log-concave 
    and $p\in (1,\infty)$.
    For every $\mu_0,\,\mu_1\in \Probabilitiesp p\Banach$ there exists an interpolated geodesic $\mu_t$ connecting $\mu_0$ to $\mu_1$ of the form
    \begin{equation}\label{eq:specific}
    \mu_t=((1-t)p^1+tp^2)_\sharp\ppi\qquad t\in [0,1]
    \end{equation}
    for some $\ppi\in\Gamma_{p,o}(\mu_0,\mu_1)$ along which \eqref{eq:cd0infty} holds.
    Moreover, if $\mu_i\leq M_i\gamma$ for $i=0,\,1$, one has
    \begin{equation}
        \label{eq:infty}
        \mu_t \le M_t\gamma\,\,\,\,\forall t\in (0,1)\quad\text{with}\quad
        M_t:=M_0^{1-t}\cdot M_1^t.
    \end{equation}
\end{theorem}
\begin{proof} Possibly replacing $\Banach$ with the closure of the span of
$K(\gamma)-x$ for some $x\in K(\gamma)$, we can assume that $\gamma$ is non-degenerate.
    Let us first suppose that 
    $\Banach$ is a closed and separable 
    (thus Polish) subspace 
    of $(\ell_\infty(\R),\|\cdot\|_\infty)$.
    $\Banach$ is therefore a Borel subset of 
    $\R^\N$ endowed with 
    the (Polish) product topology $\tau.$
    The $\ell_\infty$ distance is 
     lower semicontinuous w.r.t.~$\tau$.

    Let us consider 
    the sequence of linear operators
    $$P^n:\R^\N\to \R^\N,\qquad 
    P^n(x):=(x_1,\cdots,x_n,0,0,\cdots),$$
    whose images are the finite-dimensional spaces
    $\Banach_n:=
    \{x\in \R^\N:x_k=0\text{ for }k>n\}.$
    For all $x\in\Banach$ we clearly have 
    \begin{equation}
    \label{eq:approximation}
        P^n(x)
        \xrightarrow\tau x,\quad
        \|P^n (x)\|_\infty\uparrow 
        \|x\|_\infty        
        \quad\text{as }n\to\infty.
    \end{equation}

    Let us now set 
    \begin{displaymath}
        \gamma^n:=P^n_\sharp\gamma,\quad 
        \mu_i^n:= P^n_\sharp\mu_i,\ i=0,1,\quad
        \text{in }\Probabilities{\Banach_n}
        \subseteq \Probabilities{\R^\N}.
    \end{displaymath}
    Classical contraction properties of the entropy and of the relative densities yield
    \begin{equation}
        \label{eq:contraction}
        \RelativeEntropy{\mu_i^n}{\gamma^n}
        \le 
        \RelativeEntropy{\mu_i}{\gamma},\quad
        \mu_i^n\le M_i\gamma^n.
    \end{equation}
    Since $\gamma^n$ is log-concave in $\Banach_n$,
    we can find $\ppi^n\in \Gamma_{p,o}(\mu_0^n,\mu_1^n)$
    such that setting $\mu_t^n:=\pi^t_\sharp\ppi^n$, $\pi^t(x,y):=(1-t)x+ty$,
    we have
    \begin{equation}
        \label{eq:interpolation-n}
        \RelativeEntropy{\mu_t^n}{\gamma^n}\leq (1-t) \RelativeEntropy{\mu_0^n}{\gamma^n}+t\RelativeEntropy{\mu_1^n}{\gamma^n}
        \le 
        (1-t) \RelativeEntropy{\mu_0}{\gamma}+t\RelativeEntropy{\mu_1}{\gamma},
    \end{equation}
    \begin{equation}
        W_p^p(\mu_0^n,\mu_1^n)=
        \int_{\Banach_n\times\Banach_n} \|x-y\|_\infty^p\,\de\ppi^n(x,y)\le 
        W_p^p(\mu_0,\mu_1),
    \end{equation}
    and, if $\mu_i\le M_i\gamma$, thanks to Proposition~\ref{prop:app1}
    and Remark~\ref{rem:pth}, one has 
    \begin{equation}
        \label{eq:infty-app}
        \mu^n_t\le M_i \,\gamma^n.
    \end{equation}
    By \eqref{eq:approximation}
    we know that 
    $\ppi^n_i$ narrowly converge to 
    $\mu_i$ in $\Probabilities{\R^\N}$.
    It follows that the sequence
    $(\ppi^n)$
    is tight in 
    $\Probabilities{\R^\N\times \R^\N}$.
    We can thus extract a (not relabeled)
    subsequence narrowly converging to 
    $\ppi\in \Gamma(\mu_0,\mu_1)$.
    By the lower semicontinuity of 
    the
    $\|\cdot\|_\infty$ cost
    we have
    \begin{equation}
        \label{eq:optimality}
        \int_{\Banach\times\Banach} \|x-y\|_\infty^p\,\de\ppi(x,y)\le 
        \liminf_{n\to\infty}
        \int_{\Banach\times\Banach} \|x-y\|_\infty^p\,\de\ppi^n(x,y)\le 
        W_p^p(\mu_0,\mu_1),
    \end{equation}
    so that $\ppi$ is an optimal coupling between $\mu_0$ and $\mu_1$
    for the $p$-Wasserstein metric.
    The sequence 
    $\mu_t^n$ converges narrowly to 
    $\mu_t=\pi^t_\sharp \ppi$
    in $\Probabilities{\R^\N}$:
    It is therefore a (minimal, constant-speed) geodesic interpolating $\mu_0$ and $\mu_1$
    and satisfying, by the lower semicontinuity of 
    the relative entropy,
    \begin{displaymath}
        \RelativeEntropy{\mu_t}{\gamma}
        \le 
        \liminf_{n\to\infty}
        \RelativeEntropy{\mu_t^n}{\gamma^n}
        \le 
        (1-t) \RelativeEntropy{\mu_0}{\gamma}+t\RelativeEntropy{\mu_1}{\gamma}.
    \end{displaymath}
    Finally, if $\mu_i\le M_i\gamma$,
    we can pass to the limit 
    in \eqref{eq:infty-app},
    obtaining \eqref{eq:infty}.
    
    In the general case of 
    a separable Banach space 
    $\Banach$, we can 
    choose a sequence $(x^*_k)_{k\in \N}$
    of elements in the unit ball of the dual 
    $\Banach^*$ such that 
    \begin{equation}\label{eq:basic_sep}
        \|x\|_{\Banach}=\sup_k
        \langle x^*_k,x\rangle
    \end{equation}
    (notice that for the validity of 
    this property the separability of $\Banach$ is sufficient, as it is
    sufficient to find this family for a countable and dense subset of
    points of $\Banach$).
    The map $\iota:\Banach\to \ell_\infty(\R)$ 
    given by 
    $\iota(x):=\big(\langle x^*_k,x\rangle\big)_{k\in\N}$ 
    is an isometry, so that 
    $\tilde \Banach=\iota(\Banach)$ is
    a closed and separable subspace
    (thus Polish) of $\ell_\infty(\R).$
    The Borel $\sigma$-algebra of $\tilde\Banach$ 
    coincides with the one induced by 
    the product topology of $\R^\N$.
    Since $\iota_\sharp$ is an isometry
    of $\Probabilitiesp p\Banach$ onto
    $\Probabilitiesp p{\tilde\Banach}$
    and $\RelativeEntropy{\mu}{\gamma}=
    \RelativeEntropy{\iota_\sharp \mu}{\iota_\sharp \gamma}$,
    it is not restrictive 
    to identify $\Banach$ with $\tilde\Banach$
    and use the previous result.
\end{proof}

\begin{remark}[The case of duals of separable metric spaces]
{\rm The same proof, based on
\eqref{eq:basic_sep}, works in duals $\Banach=E^*$ of separable Banach spaces $E$, provided $\mu_0,\,\mu_1$ are tight (a property always true in the Polish setting). Indeed, these are the spaces that can be linearly and isometrically embedded in $\ell_\infty$. On the other hand, the support of any tight measure is separable, so a reduction to the separable case is always possible, as we always deal in our paper with measures absolutely continuous w.r.t. a reference measure $\gamma$.}

\end{remark}

\section{Proof of the main results}\label{sec:main}

\begin{proof}[Proof of Theorem~\ref{thm:tangent_cone}]

For $y\in K(\gamma)$ and $\varepsilon>0$ small enough that
$Z_\varepsilon=1/\gamma(B_\varepsilon(y))>1$,
consider an optimal geodesic plan supported on affine geodesics $\boldsymbol \mmu\in
\Probabilities{C([0,1];\Banach)}$ from $\mu_0$ to $\mu_1$, with $\mu_0=\gamma$, $\mu_1:=Z_\varepsilon\nchi_{B_{\varepsilon}(y)}\gamma$
and with $\mu_t=(e_t)_\sharp\boldsymbol\mu=\rho_t\gamma$, satisfying
\begin{equation}\label{eq:bounded_density}
 \|\rho_t\|_\infty\leq Z_\varepsilon\qquad\forall t\in [0,1],
\end{equation}
whose existence is ensured by Theorem~\ref{thm:CDp-Banach} (just consider the image of $\ppi$ under the map $(x_0,x_1)\mapsto \eta_{x_0,x_1}(t)=(1-t)x_0+tx_1$).
Let $\bar{\boldsymbol\mmu}$ be the averaged measure induced by 
$\boldsymbol\mmu$.

For $\mmu\times \Leb 1$-a.e.~$(\eta,t)$ we have that $\pm (\eta(1)-\eta(0))\in
C(\eta(t))$. Since, thanks to Proposition~\ref{prop:fields}(c), 
$\gamma=\mu_0\ll\bar{\boldsymbol\mmu}$ we can deduce that 
for all $x\in {\mathcal N}_{y,\epsilon}$, with $\gamma({\mathcal N}_{y,\epsilon})=0$, one has
that $(x_1-x)\in (K(x)-x)\cap -C(x)$ for some 
$x_1\in B_\epsilon(y)\cap K(\gamma)$.

Since $y\in K(\gamma)$ and $\epsilon$ are arbitrary, by a density argument
this proves that for $\gamma$-a.e. $x\in\Banach$ 
the closure of the vector space $C(x)\cap -C(x)$ 
contains $K(\gamma)-x$, hence the non-degeneracy assumption ensures its
density.

Now, let us prove the density of $D_\infty(\divgamma )$.
Taking 
into account \eqref{eq:Edwards}, it suffices to show that any $\Phi\in L^q_{w^*}(\Banach,\gamma;\Banach^*)$
satisfying
\begin{equation}\label{eq:orthogonal}
\langle\Phi,b\rangle=\int_\Banach \langle\Phi(z),b(z)\rangle
\,\de\gamma(z)=0\qquad\text{for all $b\in L^p(\Banach,\gamma;\Banach)$}
\end{equation}
vanishes $\gamma$-a.e. in $\Banach$.


Fix $\bar t\in (0,1)$ and $A\subseteq\Banach$ bounded with positive
$\gamma$-measure.
For $\epsilon>0$ and $y\in K(\gamma)$,
consider an optimal geodesic plan $\boldsymbol \mmu\in\Probabilities{C([0,1];\Banach)}$ from $\mu_0$ to $\mu_1$ supported on affine and uniformly bounded geodesics, with $\mu_0=\frac{1}{\gamma(A)}\nchi_{A}\gamma$ and $\mu_1=\frac{1}{\gamma(B_\epsilon(y))}\nchi_{B_\epsilon(y)}\gamma$,
so that $\mu_t=\rho_t\gamma$ with $\rho_t\leq
C_{\varepsilon,t}$, with 
$1/C_{\varepsilon,t}:=\gamma(A)\gamma(B_\epsilon(y))^t$.

Therefore Proposition~\ref{prop:fields}(d) for the vector field $b_{\boldsymbol\smmu}\in D_\infty(\divgamma )$, together with \eqref{eq:orthogonal}, grants
$$
\int_0^{\bar t}\int_{C([0,1];\Banach)}\langle\Phi(\eta(t)),y-\eta(0)\rangle\,\de\mmu(\eta)\,dt=
\int_0^{\bar t}\int_{C([0,1];\Banach)}\langle\Phi(\eta(t)),y-\eta(1)\rangle\,\de\mmu(\eta)\,dt.
$$
for all $\bar t\in (0,1)$. We can then estimate the previous right-hand side as
\begin{equation*}
   \bigg|\int_0^{\bar t}\int_{C([0,1];\Banach)}\langle\Phi(\eta(t)),y-\eta(1)\rangle\,\de\mmu(\eta)\,dt\bigg|\leq C_{\varepsilon,\bar t}\, \varepsilon\bar{t}\,\|\Phi\|_{L^1(\Banach,\gamma;\Banach^*)}.
\end{equation*}
We now divide both sides by $\bar t$ and send $\bar t\downarrow 0$, exploiting the continuity in $[0,1]$ of the map 
$$
t\mapsto \int_{C([0,1];\Banach)}\langle\Phi(\eta(t)),y-\eta(0)\rangle\,\de\mmu(\eta),
$$
(as this map is continuous
when $\Phi\in C_{w^*}(\Banach;\Banach^*)$ is bounded and, as a function of $\Phi$, it is
uniformly bounded in $L^q_{w^*}(\Banach,\gamma;\Banach^*)$ thanks to the uniform bounds on $\rho_t$), to get
\begin{equation*}
\bigg|\int_{C([0,1];\Banach)}\langle\Phi(\eta(0)),y-\eta(0)\rangle\,\de\mmu(\eta)\bigg|\leq C\varepsilon\|\Phi\|_{L^1(\Banach,\gamma;\Banach^*)},
\quad 
C:=\gamma(A)^{-1}.
\end{equation*}
Since the marginal of $\boldsymbol\mmu$ at $t=0$ is $\mu_0=\frac{1}{\gamma(A)}\nchi_{A}\gamma$, 
the left-hand side is representable by
\begin{equation*}
    \frac{1}{\gamma(A)}
    \int_{A}\langle\Phi(z),y-z\rangle\,\de\gamma(z).
\end{equation*}
Now send $\varepsilon$ to zero and use the arbitrariness of
$A$ to find $\langle\Phi(z),y-z\rangle=0$ for $\gamma$-a.e. $z\in\Banach$. Choosing a countable and dense set $(y_j)\subseteq K(\gamma)$, the continuity of the duality gives that $\langle\Phi(z),y-z\rangle=0$ for all $y\in K(\gamma)$ holds for $\gamma$-a.e. $z\in\Banach$.
Since we proved that $\R(K(\gamma)-z)$ is dense in $\Banach$ for
$\gamma$-a.e. $z\in\Banach$, we conclude that $\Phi(z)=0$.

\begin{remark}
   {\rm Notice that the above argument also proves that there exists a countable
family of vector fields $(b_n)$ which is dense in $L^p(\Banach,\gamma;\Banach)$
with $b_n(x)\in C(x)\cap -C(x)$ for $\gamma$-a.e. $x\in\Banach$. This provides another justification of the density of $C(x)\cap -C(x)$.} 
\end{remark}


\end{proof}

\begin{proof}[Proof of Theorem~\ref{thm:Rademacher}]
Let $f:\Banach\to\R$ be $L$-Lipschitz. We define 
\begin{equation}
    \label{eq:quotient}
    \Delta_h(x;v):=
    \frac{f(x+hv)-f(x)}h,\quad 
    x\in K(\gamma),\ v\in \Banach,\ h\neq 0.
\end{equation}
and
\begin{equation}
    \label{eq:directional}
    Df(x;v):=\lim_{h\to 0}\Delta_h(x;v),\quad
    \mathcal D(x):=\Big\{v\in \Banach:\;\lim_{h\to 0}\Delta_h(x;v)\;
    \text{exists}\Big\}.
\end{equation}We have
\begin{equation}
\label{eq:stability}
    |\Delta_h(x,v)|\le L\|v\|,\quad 
    |\Delta_h(x,u)-\Delta_h(x,v)|\le L\|u-v\|
    \quad\text{for every }u,v\in \Banach.
\end{equation}
In addition, 
$\mathcal D(x)$ is easily seen to be $1$-homogeneous,
while $v\mapsto Df(x;v)$ satisfies the same stability property as in \eqref{eq:stability}:
\begin{equation}
    \label{eq:hom}
    v\in \mathcal D(x),\ \lambda\in \R\quad\Rightarrow\quad
    \lambda v\in \mathcal D(x),\ Df(x;\lambda v)=\lambda Df(x;v),
\end{equation}
\begin{equation}
    \label{eq:stability2}
    |Df(x;v)|\le L\|v\|,\quad 
    |Df(x;u)-Df(x;v)|\le L\|u-v\|
    \quad\text{for every }u,v\in \mathcal D(x).
\end{equation}
These properties grant also that $\mathcal D(x)$ is closed; more precisely, if $\mathcal D(x)$ contains 
a set $D_0$ of directions dense in $\Banach$ and 
there exists a linear functional $\ell\in\Banach^*$ such that 
$Df(x;v)=\langle \ell,v\rangle $
for every $v\in D_0$, then $f$ is Gateaux differentiable at $x$ and $\ell$ is its differential. Given $f\in{\rm Lip}(\Banach)$, by \eqref{eq:|Df|_{*}} and Theorem~\ref{thm:general_algebra} we can find a sequence $(f_h)\subseteq C^1(\Banach)\cap L^2(\Banach,\gamma)$ such that $f_h\to f$ in $L^2(\Banach,\gamma)$ and
\begin{equation*}
    \|Df_h\|_{*}\to |Df|_*\leq |Df|_d
    \qquad\text{in $L^2(\Banach,\gamma)$},
\end{equation*}
where $|Df|_*:\Banach\to [0,L]$ is the minimal relaxed slope of $f$. With this approximating sequence, we are then able to introduce a \emph{weak} differential ${\bf D}f$ for the function $f$ (our construction is self-contained, see however \cite{Sav22} and \cite{Am_Ik_Lu_Pa} for more on this subject): first we introduce the weak differential as an abstract functional $\Lambda_f$ which acts on $D_2(\divgamma )$ as 
\begin{equation*}
    \Lambda_f(b):=-\int_{\Banach}f\divgamma  b\,\de\gamma.
\end{equation*}
Then, using the approximation result we observe that 
\begin{equation}\label{eq:apriori}
    |\Lambda_f(b)|=\lim_{h\to\infty}\bigg|\int_\Banach\langle Df_h,b\rangle\,\de\gamma\bigg|\leq\int_\Banach |Df|_*\|b\|_\Banach\,\de\gamma,
\end{equation}
which means that $\Lambda_f$ extends continuously, taking the density of $D_2(\divgamma )$ into account, to an element of $\bigl(L^2(\Banach,\gamma;\Banach)\bigr)^*$ that we still denote $\Lambda_f$.
Since $Df_h\to\Lambda_f$ in duality with $D_2(\divgamma )$,
by density we obtain that $Df_n\to\Lambda_f$ in the weak-star topology of $\bigl(L^2(\Banach,\gamma;\Banach)\bigr)^*$. Next, we invoke \eqref{eq:Edwards} to represent $\Lambda_f$ as
\begin{equation*}
    \Lambda_f(b)=\int_\Banach\langle{\bf D}f,b\rangle\,\de\gamma
    \qquad\forall b\in L^2(\Banach,\gamma;\Banach)
\end{equation*}
for some ${\bf D}f\in L^2_{w^*}(\Banach,\gamma;\Banach^*)$.

As in the proof of Theorem~\ref{thm:tangent_cone}, for $y\in K(\gamma)$
and $\varepsilon>0$ sufficiently small such that $Z_\varepsilon
=1/\gamma(B_\varepsilon(y))>1$, we
consider an optimal geodesic plan $\boldsymbol \mmu\in
\Probabilities{C([0,1];\Banach)}$ from $\mu_0$ to $\mu_1$, with $\mu_0=\gamma$, $\mu_1:=Z_\varepsilon\nchi_{B_{\varepsilon}(y)}\gamma$,
supported on affine geodesics
and with $\mu_t=(e_t)_\sharp \boldsymbol\mu=\rho_t\gamma$ satisfying \eqref{eq:bounded_density}.

In order to relate $\langle {\bf D}f(x),v\rangle$ to the directional derivatives $Df(x;v)$, for $A\subseteq C([0,1];\Banach)$ bounded Borel and $t_0,\,t_1\in [0,1]$, we pass to the limit as $h\to\infty$ in the following
\begin{equation}
\label{eq:passtolim}
    \int_A\int_{t_1}^{t_2} 
\langle D f_h(\eta(s)),\eta'(s)\rangle\,\de s\,\de \boldsymbol \mmu(\eta)=\int_A\bigl(f_h(\eta(t_2))-f_h(\eta(t_1))\bigr)\,\de\boldsymbol \mmu(\eta)
\end{equation}
to obtain
\begin{equation}
\label{eq:crucial2}
    \int_A\int_{t_1}^{t_2} 
\langle {\bf D }f(\eta(s)),\eta'(s)\rangle\,\de s\,\de \boldsymbol \mmu(\eta)=\int_A\bigl(f(\eta(t_2))-f(\eta(t_1))\bigr)\,\de\boldsymbol \mmu(\eta).
\end{equation}
To do so, observe that the convergence of the right-hand side is obvious, 
while the convergence of the left-hand side can be obtained noticing that
for all $s\in (t_1,t_2)$ the integral
$$
\int_A\langle {\bf D} f(\eta(s)),\eta'(s)\rangle\,\de\mmu(\eta)
$$
corresponds to integration of ${\bf D}f$ against the vector field 
$b_s\in L^2(\Banach,\gamma;\Banach)$ such that
$b_s\gamma=(e_s)_\sharp(\eta'(s)\eeta)$,
and analogously for $Df_h$.

On the other hand, the properties of Lipschitz functions on the real line grant that for all $x_0,\,x_1\in \Banach$ 
one has
$x_1-x_0\in \mathcal D(x_t)$ with $x_t=(1-t)x_0+tx_1$ and 
$\frac d{dt}f(x_t)=Df(x_t;x_1-x_0)$ for $\Leb 1$-a.e.~$t\in (0,1)$. Therefore, taking into account that $\eeta$ is concentrated on affine curves, we have also
\begin{equation}\label{eq:crucial3}
\int_A\int_{t_1}^{t_2}  Df(\eta(s);\eta'(s))\,\de s\,\de \boldsymbol \mmu(\eta)=\int_A \bigl(f(\eta(t_2))-f(\eta(t_1))\bigr)\,\de\boldsymbol \mmu(\eta).
\end{equation}

Since $A$ is arbitrary, comparing the identities \eqref{eq:crucial2}
and \eqref{eq:crucial3} we obtain that for a countable set of
times $T$, dense in $(0,1)$, there exists a $\boldsymbol\mmu$-negligible set $\mathcal N$ of affine curves such that
$$
\int_{t_1}^{t_2} 
\langle {\bf D} f(\eta(s)),\eta(1)-\eta(0)\rangle\,\de s
=
\int_{t_1}^{t_2} 
Df(\eta(s);\eta(1)-\eta(0))\,\de s
\qquad \forall t_1,\,t_2\in (0,1)\setminus T
$$
for any $\eta\in C([0,1];\Banach)\setminus \mathcal N$. By density, this equality
extends to all $t_1,\,t_2\in [0,1]$. It follows that
\begin{equation}
   \label{eq:coincidence_ter}
    \langle {\bf D}f(\eta(t)),\eta(1)-\eta(0)\rangle=
    Df(\eta(t);\eta(1)-\eta(0))\quad\text{for $\Leb{1}$-a.e. $t\in (0,1)$,}
\end{equation}
for all $\eta\in C([0,1];\Banach)\setminus \mathcal N$.
Notice that we can also replace $\eta(0)$ with $\eta(t)$ in the previous formulae by $1$-homogeneity.

Let $\bar{\boldsymbol\mmu}$ be the averaged measure, namely the image measure of $\boldsymbol\mmu\times \Leb 1$ through the map 
$(\eta,t)\to (1-t)\eta(0)+t\eta(1)$ and
recall that Proposition~\ref{prop:fields}(c) grants $\mu_0=\gamma\ll\bar{\boldsymbol\mmu}$. Hence, from
\eqref{eq:coincidence_ter} we deduce that for
$\gamma$-a.e.~$x\in\Banach$
the following property holds
\begin{equation}
    \label{eq:coincidence_bis}
    \pm (x_1-x)\in\mathcal D(x)\,\,\,\text{and}\,\,\, 
    \langle {\bf D}f(x),x_1-x\rangle=Df(x;x_1-x)
    \quad\text{for some }x_1\in B_\varepsilon(y)\cap K(\gamma).
\end{equation}
By choosing a vanishing sequence $\varepsilon_n\downarrow0$, the
separability of $K(\gamma)$, the closedness of $\mathcal D(x)$ and the continuity property \eqref{eq:stability2}
we get 
\begin{equation}
    \label{eq:coincidence}
    \pm(y-x)\in\mathcal D(x)\quad\text{and}\quad 
    \langle {\bf D}f(x),y-x\rangle=Df(x;y-x) 
    \qquad\text{for all $y\in K(\gamma)$.}
\end{equation}
for $\gamma$-a.e.~$x\in\Banach$. Recalling that, by Theorem~\ref{thm:tangent_cone},
$\overline{\R_+(K(\gamma)-x)}$ is equal to $\Banach$ for $\gamma$-a.e. $x\in\Banach$,
we can conclude from \eqref{eq:coincidence} that $\gamma$-a.e. $x\in\Banach$ the function
$f$ is Gateaux differentiable at $x$ and $Df(x)={\bf D}f(x)$.
%
%
%
\end{proof}

%
%
        

\begin{proof}[Proof of Theorem~\ref{thm:closability-Banach}]

Let us consider, first, the case $p\in [1,\infty]$ with strong topologies.
By linearity, we need only to show that, whenever $(f_h)\subseteq \Lip(\Banach)$ is convergent in $L^1(\Banach,\gamma)$ to $0$, with 
$$\lim_{h,\,k\to\infty}
\int_\Banach\|D (f_h-f_k)\|^p_*\,\de\gamma= 0,
$$ 
then $\int_\Banach\|D f_h\|^p_*\,\de\gamma\to 0$. We denote
by $\Phi$ the limit in the strong topology of $L^p_{w^*}(\Banach,\gamma;\Banach^*)$ of
$Df_h$. For $b\in D_\infty(\divgamma )$ we can pass to the limit in
$$
\int_\Banach \langle Df_h,b\rangle\,\de\gamma=-
\int_\Banach f_h\divgamma b\,\de\gamma
$$
to get $\langle\Phi,b\rangle=0$ $\gamma$-a.e. in $\Banach$. Now, 
setting $\hat{\Phi}=\Phi/(1+\|\Phi\|_*)\in L^\infty_{w^*}(\Banach,\gamma;\Banach^*)$, from
$\langle\hat{\Phi},b\rangle=0$ $\gamma$-a.e.
and from the density of 
$D_\infty(\divgamma)$ in $L^{\color{blue} 1}(\Banach,\gamma;\Banach)$
and $\eqref{eq:Edwards}$ we obtain that $\Phi=\hat{\Phi}=0$
$\gamma$-a.e. in $\Banach$. 


Next, we consider the case of the weak-star topology of
$L^p_{w^*}(\Banach,\gamma;\Banach^*)$, $p\in (1,\infty)$. Any limit
point $\Phi$ with respect to this topology of $Df_h$ must satisfy
$$
\int_\Banach\langle \Phi,b\rangle\,\de\gamma=-
\int_\Banach f\divgamma b\,\de\gamma
\qquad\forall b\in D_\infty(\divgamma).
$$
On the other hand, because of \eqref{eq:dimarino}, it follows that
$\Phi$ and $Df$ coincide on $D_\infty(\divgamma)$. Hence
that $\Phi=Df$. By $w^*$-compactness, this 
proves that the whole sequence $(Df_h)$ $w^*$-converges to $Df$.
\newline
For what concerns the case $p=\infty$ we similarly exploit the fact that weak star convergence in $L^2_{w^*}(\Banach,\gamma;\Banach^*)$ and boundedness in $L^\infty_{w^*}(\Banach,\gamma;\Banach^*)$ implies weak star convergence in $L^\infty_{w^*}(\Banach,\gamma;\Banach^*)$, thanks to the density of $L^2(\Banach,\gamma;\Banach)$ into $L^1(\Banach,\gamma;\Banach)$.
\end{proof}

\begin{proof}[Proof of Corollary~\ref{cor:closability-formp}]
It is an immediate consequence of sequential compactness and lower
semicontinuity with respect to the weak-star topologies (notice also
that the predual of $L^p(\Banach,\gamma;\Banach^*)$ is separable).
\end{proof}

\section{A log-concave measure with no closable directional Dirichlet form}\label{sec:badgamma}

In this section, we present a simple construction of a log-concave measure
on a separable Hilbert space exhibiting several pathological properties.
The constructed measure is a variant of a branching Markov chain where the branching is governed by a fixed deterministic tree.  This class of stochastic processes was studied by Benjamini and Peres in \cite{Benjamini_Peres}. 

\begin{theorem}
There exists a compactly supported, log-concave and non-degenerate $\nu\in\Probabilities{\Hilbert}$ on a separable Hilbert space $(\Hilbert,|\cdot|)$ such that:
\begin{itemize}
    \item[(a)] $\nu$ has no admissible shifts, i.e. for any $h\in \Hilbert \setminus \{0\}$ 
    $$\nu \perp (\tau_{h})_\sharp \nu,\qquad\text{with $\tau_h (z) = z + h$},$$
    so that $\nu$ is orthogonal
    to any Gaussian measure, $\nu$ is not Skorohod differentiable and almost surely the conditional measures on lines are Dirac masses;
    \item[(b)] for every $h\in\Hilbert\setminus \{0\}$ there exist smooth cylindrical functions $u_n$ such that
    $$
    u_n \to 0 \ \text{in} \ L^2(\Hilbert,\nu)
    \quad\text{with}\quad\partial_h u_n \equiv 1 \ \text {for every} \ n \in\N.
    $$
    Consequently, the quadratic form
    $$
    u\mapsto\int_\Hilbert |\partial_{h}u|^2 \,\de \nu 
    $$
    is not closable in $L^2(\Hilbert,\nu)$.
\end{itemize}
\end{theorem}

\begin{proof}

\noindent\textbf{Construction of the measure $\nu$.}\par

Let us identify a countably branching tree with the set 
$$
T := \bigsqcup_{m \geq 0}\mathbb{N}^{m}.
$$
One may conveniently think of $T$ as a set of finite words from the alphabet $\N=\{1,2,\ldots\}$, where the empty word $\emptyset$ represents the root of the tree and for any $w \in T$ $(w, 1), (w, 2), \ldots$ are the direct children of $w$.
Identify $\Hilbert$ with $\ell^2 (T)$, and denote its elements
by $x=(x_w)_{w\in T}$: since $T$ is countable, $\Hilbert$
is a separable Hilbert space.

Set $R:=8/7$, $a_k=1/(8k)$ for $k\geq 1$ and, for $r>0$,
$$
\mu_r:=\rho_r\Leb{1}\quad\text{with}\quad
\rho_r(y)  := \frac{1}{G(r)}\nchi_{[-r, r]}(y) e^{-y^2},\quad
G(r) := \int_{-r}^r e^{-y^2}\,\de y.
$$

Now, let us construct a tree-indexed Markov chain $(X_w)_{w \in T}$ by induction
$$
\operatorname{Law}(X_{\emptyset})=\mu_R,\qquad\operatorname{Law}(X_{(w,k)} | X_w = y) = \mu_{1 + a_k y}
$$
with children conditionally independent given their parent.

Since $a_k R \leq 1/7$ for any $k\geq 1$, by induction on the length of $w$ we have the following bounds:
$$
|X_w| \leq R, \qquad 1 - \frac{1}{7} \leq 1 + a_k X_w \leq 1 + \frac{1}{7}.
$$
Now, let us pick positive scales
$$
\lambda_{\emptyset} := 1, \qquad \lambda_{(w,k)} := 2^{-(k + 1)}\lambda_{w}
$$
and set $Z_w := \lambda_w X_w$. Since $\tau:=\sum_{k = 1}^{\infty}2^{-2(k + 1)} < 1$ one has 
$$\sum_{w\in\N^{m+1}}\lambda_w^2=\sum_{w\in\N^m}\sum_{k=1}^\infty\lambda_{(w,k)}^2\leq
\tau\sum_{w\in\N^{m}}\lambda_w^2,$$ 
hence
$$
C:=\sum_{w\in T}\lambda_w^2 =
\sum_{m=1}^\infty\sum_{w\in\N^m}\lambda_w^2 < \infty.
$$
For $Z = (Z_w)_{w \in T}$ this immediately results in
$\|Z\|_{\ell_2}^2 \leq C R^2,$
in particular $Z$ is an $\Hilbert$--valued random vector. Letting $\nu := \operatorname{Law}(Z)$,
it is clear that $\nu$ is supported on the compact Hilbert cube
$$\bigl\{z\in\Hilbert:\ |z_w| \leq R \lambda_w\,\,\forall w\in T\bigr\}.$$

\noindent\textbf{Log-concavity of $\nu$.}\par
Let $F$ be a finite subset closed by ancestor of $T$ and let $E(F)$ denote its parent-child edges. By independence, the density of the law of
$X_F := (X_w)_{w\in F}$ is
$$
f_{F}(x) = 
\rho_R(x_{\emptyset})
\prod_{(w, (w,k)) \in E(F)} \frac{1}{G(1 + a_k x_w)}e^{-x_{(w, k)}^2}\nchi_{[-(1 + a_k x_w), (1 + a_k x_w)]}(x_{(w,k)}) .
$$
It is easy to see that the support of $f_F$ is the convex polytope 
$$
\Omega_F := \bigl\{|x_{\emptyset}| \leq R, \ |x_{(w,k)}|\leq 1+a_kx_w \,\,\forall (w,k)\bigr\}.
$$
Put $L(r) := \log G(r)$, so that
$$
L'(r) = 2e^{-r^2}/G(r), \qquad L''(r) = -4r e^{-r^2}/G(r) - 4e^{-2r^2}/G^2(r).
$$
Taking into account the elementary estimate
$G(r) \geq 2r e^{-r^2}$ we easily obtain
$$
-6 \leq L''(r) < 0\qquad\forall r\geq\frac{1}{2}. 
$$

Now it is easy to see that $f_F$ is log-concave. Indeed,
$$
\log f_F = \operatorname{constant} - \sum_{w\in F}x^{2}_{w} - 
\sum_{(w, (w,k)) \in E(F)} L(1 + a_k x_w).
$$
The Hessian of $\log f_F$ is diagonal and for each $w \in F$
$$
\partial^{2}_{x_{w}} \log f_F \leq -2 - \sum_{k=1}^\infty a_{k}^2 L''(1 + a_k x_w) \leq -2 + 6 \sum_{k = 1}^{\infty}a^2_k =
-2+\frac{\pi^2}{64}< 0.
$$
Since $Z_F=(\lambda_w X_w)_{w\in F}$ is the result of an invertible scaling of $X_F$ it is clear that $\operatorname{Law}(Z_F)$ is log-concave as well, and the log-concavity of $\nu=\operatorname{Law}(Z)$ follows by the weak limit, considering an exhausting family $F_m\subseteq T$ (for example, words with at most $m$ letters, using only the characters
$1,\ldots,m$).

\smallskip
\noindent\textbf{Non-degeneracy of $\nu$.}\par

To prove the non-degeneracy of $\nu$, one can observe that all random variables
$X_w$ are centered and pairwise orthogonal in $L^2$. Indeed, let $w_1 , w_2$ be two vertices of the tree $T$ and let $w_0$ be their closest common ancestor.
If $w_0$ coincides with $w_1$ or $w_2$ then orthogonality follows by the conditional symmetry of the child distribution, otherwise it follows by the conditional independence of different child sub-trees of $w_0$. 
Since $\mathbb{E}x^{2}_w > 0$ and $\mathbb{E}x_w = 0$ for each $w\in T$,
we obtain 
$$
\int_\Hilbert|\langle h,z\rangle|^2\,\de\nu(z)=
\mathbb{E}(\langle h, Z\rangle^2) = \sum_{w\in T}\lambda_w^2 h_w^2 \mathbb{E}x^2_w > 0
\qquad\text{for any~$h\in\Hilbert\setminus \{0\}$}.
$$

\smallskip
\noindent\textbf{Reconstruction property of $\nu$.}\par
The pathological properties of $\nu$ will follow from the reconstruction property:
an infinite family of children of a given vertex reveals its value through the near-boundary observations. 

In order to prove the singularity of shifts we need
the following proposition. Recall that in the proof of log-concavity we crucially used the fact that $(a_k)\in\ell^2(\N)$.
Here, instead, we use the property $(a_k)\notin\ell^1(\N)$. 

\begin{proposition*}
Fix $w \in T$ and any deterministic sequence of signs $(\sigma_k)$ with 
$\sigma_k \in \{-1, 1\}$. Then 
\begin{equation}\label{eq:reconstruction}
X_w = \sup_{k \geq 1} \frac{\sigma_k X_{(w,k)} - 1}{a_k}
\qquad\text{almost surely.}
\end{equation}
\end{proposition*}
\begin{proof} For each $k$ the inequality
$$
\frac{\sigma_k X_{(w,k)} - 1}{a_k} \leq X_w
$$
is trivial. 
Now since the children are conditionally independent given their parent's value and have densities uniformly bounded from below and above, 
for any $\varepsilon>0$ the events
$$
\Omega_{w, k, \varepsilon} = \{\sigma_k X_{w, k} > 1 + a_k (y - \varepsilon)\} 
$$
are conditionally independent given $X_w = y$ and have probabilities greater or equal
$\tilde{C}\varepsilon a_k$ for some constant $\tilde{C}$ that does not depend on $k$. Now the main claim
trivially follows by $\sum a_k = \infty$ and the Borel-Cantelli lemma applied conditionally on $X_w = y$.
\end{proof}

\smallskip
\noindent\textbf{Mutual singularity of shifts.}\par
Fix $h\in\Hilbert\setminus \{0\}$ and define $g_w := h_w/\lambda_w$.
Let us fix $\bar w$ such that $g_{\bar w} \neq 0$. Due to the symmetry we may assume that
$g_{\bar w} > 0$. Now let us pick deterministic signs $(\sigma_k)$ such that
$\sigma_k g_{(\bar w,k)}\leq 0$. Let us define a Borel function
$\mathcal{R}:\Hilbert\to\R$ by
$$
\mathcal{R}(x) := \sup_{k \geq 1}\frac{\sigma_k x_{(\bar w,k)} - 1}{a_k}.
$$
As we have already seen above, with probability 1 we have the equality
$$
\mathcal{R}(X) = X_{\bar w},
$$
so that $\mathcal R(z_w/\lambda_w)=z_{\bar w}/\lambda_{\bar w}$ for $\nu$-a.e. $z\in\Hilbert$.
At the same time, due to the choice of $(\sigma_k)$, we have
${\mathcal R}(x+g)\leq \mathcal{R}(x)$. Hence, with probability 1
one has 
$$
\mathcal{R}(X + g) \leq \mathcal{R}(X) = X_{\bar w} < X_{\bar w} 
+ g_{\bar w} = (X + g)_{\bar w},
$$
so that $\mathcal R((z+g)_w)/\lambda_w)<(z+g)_{\bar w}/\lambda_{\bar w}$
for $\nu$-a.e. $z$. This proves $\nu \perp (\tau_h)_\sharp \nu$.

\smallskip
\noindent\textbf{Orthogonality to Gaussian measures, failure of Skorohod differentiability and structure of conditional measures on lines.}\par

Let $\mu$ be a Gaussian measure in $\Hilbert$ and assume that $\mu=\mu^a+\mu^s$ with
$\mu^a\ll\nu$ and $\mu^s\perp\nu$. Without loss of generality we can assume that $\mu$ is non-degenerate
and fix a vector $h\in\Hilbert\setminus\{0\}$ in the Cameron-Martin space of $\mu$. Then
$$
\|\mu-(\tau_{th})_\sharp\mu\|_{TV}\to 0\quad\text{and}\quad
\|\mu^s-(\tau_{th})_\sharp\mu^s\|_{TV}\to 0
$$
as $t\to 0$. It follows that $\|\mu^a-(\tau_{th})_\sharp\mu^a\|_{TV}\to 0$, but this is not possible, as $\mu^a$ is concentrated on a set
whose translates along $h$ are $\nu$-negligible, unless $\mu^a=0$.

Recall that $\gamma\in\Probabilities{\Hilbert}$ is said to be Skorohod differentiable along $h\in\Hilbert$ if 
$$
t\mapsto \int_\Hilbert f(x-th)\,\de\gamma(x)\qquad
\text{is differentiable in $\R$ for all $f\in C_b(\Hilbert)$.}
$$
On the real line, Skorohod differentiable measures are absolutely continuous. 

By Theorem~3.5.1(iii) of \cite{Bogachev}, Skorohod differentiability
along $h\neq 0$ implies Skorohod differentiability of $\theta$-almost all 
the conditional measures on the
lines $z+\R h$, $z\in h^\perp$, with $\theta=(\pi_{h^\perp})_\sharp\mu$ (and even the converse holds, if one adds an integrability condition for the logarithmic derivatives of the conditional measures). For the measure $\nu$, where it Skorohod differentiable, the conditional measure would be absolutely continuous with respect to $\Leb{1}$; but this can be easily ruled out using the mutual singularity of shifts. In addition, 
since $\theta$-almost all conditional measures are log-concave
(see Theorem~4.3.6 of \cite{Bogachev}), the only possibility left is
that they are Dirac masses.

\smallskip
\noindent\textbf{Non-closability of directional forms.}\par
We use the same notation as above for $h$, $g$, with the same choice of $\bar w$. For $k\in\N$ let us define
$$
\ell_k(z) := \frac{1 + a_k z_{\bar w} / \lambda_{\bar w} - 
\sigma_k z_{(\bar w, k)} / \lambda_{(\bar w,k)}}
{a_k g_{\bar w} - \sigma_k g_{(\bar w,k)}}.
$$
It is easy to see that
$$
\partial_{h}\ell_k \equiv 1.
$$
Moreover, almost surely \eqref{eq:reconstruction} and
$\sigma_kg_{(\bar w,k)}\leq 0$ give
$$
0 \leq\ell_k (Z) \leq
\frac{1}{g_{\bar w}}
\left(X_{\bar w}-\frac{\sigma_k X_{(\bar w,k)}-1}{a_k}\right).
$$
Now let us define
$$
u_n := \min_{1 \leq k \leq n} \ell_k.  
$$
It is readily seen that 
$$
\partial_{h} u_n = 1\qquad\text{$\nu$-almost surely.}
$$
and by the dominated convergence and \eqref{eq:reconstruction}, $u_n \to 0$ in $L^2(\Hilbert,\nu)$.
The functions $u_n$ are Lipschitz, cylindrical but not smooth, nevertheless,
they can be made smooth by considering finite-dimensional convolutions along the coordinates $z_{\bar w}$ and 
$z_{(\bar\omega,1)},\ldots z_{(\bar\omega,n)}$
with the standard heat kernel.
In particular, the equality
$\partial_{h} u_n = 1$ would  be preserved.
\end{proof}

%

\section{Relation to the tangent bundle}\label{sec:bundle}

We are going to introduce here the notion of tangent bundle $T_\gamma\Banach$ associated with the weighted Banach space $(\Banach,\gamma)$. The notion we are going to present here has been introduced in \cite{DMLP25}, but we shall follow the presentation from \cite{Pasqualetto_Rajala}, by specializing some of the concepts introduced there to our particular case.
\newline
First we recall the notion of measurable bundle (see Definition~2.10 of \cite{Pasqualetto_Rajala}), which is preliminary to the notion of $q$-tangent bundle.
\begin{definition}
    Let $(X,\Sigma)$ be a measurable space and $\Banach$ a Banach space.
Then a multivalued mapping $\textbf{E}:X\to\Banach$ is said to be a measurable $\Banach$-bundle on $X$ provided it is weakly measurable and $\textbf{E}(x)$ is a closed vector subspace of $\Banach$ for every $x\in X$.
\end{definition}
With the previous notion at hand, replacing a general measurable space by our weighted Banach space $(\Banach,\gamma)$, we can speak about the $q$-section space associated to a bundle $\textbf{E}$, by defining it as follows
\begin{equation*}
    \Gamma_q(\textbf{E}):=\left\{v\in L^q(\Banach,\gamma;\Banach):\;v(x)\in\textbf{E}(x)\;\text{for
    $\gamma$-a.e. $x\in\Banach$}\right\}.
\end{equation*}

Note that by Proposition 2.22 of \cite{LPR21} (there the proof is for the Euclidean space $\R^n$ but it is easy to see that it adapts to the case of separable Banach spaces) the previous definition provides a different representation of bundles via their sections, in the sense that a closed vector space of vector fields which is an $L^\infty$-module uniquely determines
a bundle $\textbf{E}$ containing them, minimal up to $\gamma$-a.e. equality (see also the discussion after Definition~2.10 of \cite{Pasqualetto_Rajala}).

In order to introduce the concept of $q$-tangent bundle we recall 
Definition~\ref{def:qdiv} of weighted divergence of a vector field.
Now, we can introduce (see for instance Definition 2.11 of \cite{Pasqualetto_Rajala}) the $\gamma$-tangent bundle associated to $(\Banach,\gamma)$ as follows.

\begin{definition}[$\gamma$-tangent bundle $T_\gamma\Banach$]
    For $q\in [1,\infty]$ we define the $q$-tangent bundle associated to $(\Banach,\gamma)$, and we call it $T_{\gamma,q}\Banach$, as the unique measurable $\Banach$-bundle such that 
    \begin{equation*}
        \Gamma_q(T_{\gamma,q}\Banach)={\rm cl}_{L^q(\Banach,\gamma;\Banach)}\big(D_q(\divgamma )\big).
    \end{equation*}
\end{definition}

Although it is clear from the above discussion that the problem of closability is settled in the log-concave framework, we would like to investigate its relation with the above notion of tangent bundle, as it provides a dual point of view on closability. Our next result explores this connection, see also \cite{Alberti_Bate_Marchese} for a detailed discussion of closability of differential operators in the
metric measure space $(\R^d,d_{\rm {eucl}},\mu)$
in connection with the $\mu$-decomposability bundle.

\begin{proposition}
\label{prop:equiv_tangent}
    Let $(\Banach,\gamma)$ be a weighted and separable Banach space, with $\gamma\in\Probabilities{\Banach}$. Then, with
    $p\in [1,\infty)$, $q=p/(p-1)$, let us consider the following
    properties:
    \begin{enumerate}
        \item $T_{\gamma,q}\Banach(x)=\Banach$ for $\gamma$-a.e. $x\in\Banach$.
        \item The energy form $\cE_{\gamma,p}$ is closable in $C^1(\Banach)$. 
        \item $\overline{\rm span}^\Banach({\rm supp}(\gamma)-x)=\Banach$ for 
        all $x\in {\rm supp}(\gamma)$.
    \end{enumerate}
    Then $(1)\Rightarrow (2)\Rightarrow (3)$ and, if $\gamma$ is log-concave, $(3)\Rightarrow(1)$. \\
    In particular, under the log-concavity assumption, thanks to Theorem~\ref{thm:closability-Banach} all of them hold.
\end{proposition}
\begin{proof}
(1)$\implies$(2). Let $(f_n)\subseteq L^p(\Banach,\gamma)$ be a sequence of functions such that $f_n\to 0$ in $L^p(\Banach,\gamma)$ and $Df_n\to\Phi$ in $L^p(\Banach,\gamma;\Banach^*)$. If we now let $v\in D_q(\divgamma)$ we get
\begin{equation*}
    \int_\Banach \langle Df_n,v\rangle\,\de\gamma=-\int_\Banach f_n\divgamma v\,\de\gamma\quad\forall n\in\N
\end{equation*}
and passing to the limit as $n\to\infty$ the latter yields
\begin{equation*}
    \int_\Banach\langle\Phi,v\rangle\,\de\gamma=0\qquad\text{for all}\;v\in D_q(\divgamma).
\end{equation*}
Using the assumption we can extend the previous identity to all $v\in L^q(\Banach,\gamma;\Banach^*)$, which allows to infer $\Phi\equiv 0$ in $L^q(\Banach,\gamma;\Banach^*)$ and hence the closability.
\newline
(2)$\implies$(3). Suppose that (3) fails for some $x\in {\rm supp}(\gamma)$: Setting $V:=\overline{\rm span}^\Banach({\rm supp}(\gamma)-x)\subset\Banach$, we have that there exists $x_0\in\Banach$ such that ${\rm dist}(x_0,V)=d>0$. Define now a linear functional $\ell$ on $V+\R x_0$ by setting $\ell(x+tx_0)=t$ for all $x\in V$, $t\in\R$. It is clear that such a functional is linear and continuous; therefore, by the Hahn-Banach Theorem, it can be extended to all of $\Banach$. With a slight abuse of notation, we also denote by $\ell\in\Banach^*$ the extension and we observe that $\ell$ is constant on ${\rm supp}(\gamma)$ since for all $y\in {\rm supp}(\gamma)$ we have that $y-x\in V\subseteq{\rm Ker\,}\ell$, so that $\ell(y)=\ell(y-x)+\ell(x)=\ell(x)$. Finally for all $x\in\Banach$ we set $\tilde{\ell}(x):=\ell(x)-\ell(x_0)$, where $x_0\in {\rm supp}(\gamma)$. Clearly $\tilde{\ell}(x)=0$ for $\gamma$-a.e. $x\in\Banach$, however $D\tilde{\ell}=\ell\neq 0$, contradicting closability.
\newline

(3)$\implies$(1). We take two points $x,y\in K(\gamma)$ and consider, for $\varepsilon>0$, the measures $\mu_0=\frac{\nchi_{B_\varepsilon(x)}}{\gamma(B_\varepsilon(x))}\gamma$ and $\mu_1=\frac{\nchi_{B_\varepsilon(y)}}{\gamma(B_\varepsilon(y))}\gamma$. Thanks to Theorem~\ref{thm:CDp-Banach} we find an optimal dynamic plan $\boldsymbol\mmu\in\Probabilities{C([0,1];\Banach)}$ between these two measures that is concentrated on affine geodesics and has marginals 
$\mu_t$ with densities uniformly bounded in $L^\infty(\Banach,\gamma)$ by 
$$
C_\varepsilon:=\max\left\{\frac{1}{\gamma(B_\varepsilon(x))},\frac{1}{\gamma(B_\varepsilon(y))}\right\}.
$$
Now, the vector field $b_{\boldsymbol\smmu}$ induced by
$\boldsymbol\mmu$ as in Proposition~\ref{prop:fields}, namely
(recall that in this case $\eta'(t)=\eta(1)-\eta(0)$, so that
the integration in $(0,1)$ provides the density $\rho$)
\begin{equation*}
    b_{\boldsymbol\smmu}(z):=\rho(z)\int_{C([0,1];\Banach)\times[0,1]}(\eta(1)-\eta(0))\,\de\boldsymbol\mmu_z(\eta,t),
\end{equation*}
with $\bar{\boldsymbol\mmu}=\rho\gamma$,
belongs to $L^\infty(\Banach,\gamma;\Banach)$
and satisfies, by Proposition~\ref{prop:fields}(b),
$\divgamma(b_{\boldsymbol\smmu})\in L^\infty(\Banach,\gamma)$.

We claim that $b_{\boldsymbol\smmu}$ points almost in the direction of $y-x$: indeed, for $\boldsymbol\mmu$-a.e. $\eta$ we have
\begin{equation*}
    \|(\eta(1)-\eta(0))-(y-x)\|_\Banach\leq 2\varepsilon,
\end{equation*}
thanks to the bounds on the supports of $\mu_0$ and $\mu_1$. 
Therefore we get
\begin{equation*}
    \|b_{\boldsymbol\smmu}(z)-\rho(z)(y-x)\|_\Banach\leq 2\varepsilon\rho(z).
\end{equation*}
By definition of $T_\gamma\Banach$ we have that $b_{\boldsymbol\smmu}(z)\in T_\gamma\Banach(z)$ for $\gamma$-a.e. $z\in\Banach$, whence 
\begin{equation}\label{eq:new11}
{\rm dist}(y-x,T_\gamma\Banach(z))\leq 2\varepsilon
\qquad\text{for $\gamma$-a.e. $z\in\{\rho>0\}$}.
\end{equation}

Now, we claim that $\rho(z)>0$ for $\gamma$-a.e. $z\in B_{\varepsilon}(x)$, equivalently $\mu_0\ll\rho\gamma$. This absolute continuity property is statement
(c) of Proposition~\ref{prop:fields}. This, in conjunction with
\eqref{eq:new11}, implies that 
\begin{equation*}
    {\rm dist}(y-x,T_\gamma\Banach(z))\leq 2\varepsilon\qquad\text{for $\gamma$-a.e. $z\in B_{\varepsilon}(x)$}.
\end{equation*}
Now choose a countable and dense set $(v_i)_{i\in\N}\subset K(\gamma)$ and find a Borel set $N$ with $\gamma(N)=0$ such that 
\begin{equation*}
    {\rm dist}(v_i-v_j,T_\gamma\Banach(z))\leq\frac{1}{n}\qquad\text{for all}\,z\in K(\gamma)\setminus N,\;\forall i,j,n\in\N.
\end{equation*}
Now for all $z\in K(\gamma)\setminus N$ and $j\in\N$ we find $v_{j_n}$ such that $\|v_{j_n}-z\|\leq\frac{1}{n}$, so that 
\begin{equation*}
    {\rm dist}(v_j-z,T_\gamma\Banach(z))\leq {\rm dist}(v_j-v_{j_n},T_\gamma\Banach(z))+ {\rm dist}(v_{j_n}-z,T_\gamma\Banach(z))\leq\frac{2}{n}.
\end{equation*}
The latter means that $v_j-z\in T_\gamma\Banach(z)$ for all $j\in\N$, for all $z\in K(\gamma)\setminus N$, and therefore (by closedness of $T_\gamma\Banach(z)$) proves that $\Banach=\overline{\rm span}(K(\gamma)-z)\subseteq T_\gamma\Banach(z)$ for all $z\in K(\gamma)\setminus N$, thus concluding the proof.
\end{proof}

Finally, it is worth spending a few words to compare the notion of tangent space $T_\gamma\Banach$ with the one of \emph{decomposability bundle} of the measure $\gamma$, introduced in \cite{AM16}, since they both give a notion of tangent space which is somehow associated to the measure $\gamma$. The case of $(\R^d,{\rm d}_{\rm eucl.},\gamma)$, where $\gamma$ is a non-degenerate log-concave measure, is somehow trivial: indeed it must be that $\gamma=e^{-V}\mathscr{L}^d$, with $V$ convex function. In this case one clearly has $V(\gamma,x)=\R^d$ for $\gamma$-a.e. $x\in\R^d$ and at the same time (for example by Proposition \ref{prop:equiv_tangent}) $T_\gamma\R^d(x)=\R^d$ for $\gamma$-a.e. $x\in\R^d$. However, the notion of tangent bundle is much weaker than that of differentiability bundle: in order to have a non-trivial tangent bundle the space must have a sufficient number of non-constant absolutely continuous curves ``moving continuously" in the support of the measure, while for the differentiability bundle one simply needs sufficiently many ``curve fragments'' (namely Lipschitz images of compact sets of $\R$). The space $(\R,|\cdot|,\mathscr L^1_{|K})$, where $K$ is a fat Cantor, is a concrete example where one can witness the difference between these two concepts: from the point of view of the differentiability bundle one clearly has $V(\mathscr L^1_{|K},x)=\R$ for $\mathscr L^1_{|K}$-a.e. $x$. However any vector field (curve) $\eta$ with bounded divergence is forced to be absolutely continuous, and since $\eta$ is zero on $[0,1]\setminus K$ (because the measure does not see it), this forces it to be $0$ also inside $K$ (since $K$ has empty interior). Therefore one gets $T_{\mathscr L^1_{|K}}\R(x)=\{0\}$ for $\mathscr L^1_{|K}$-a.e. $x$. The matter becomes subtler in infinite dimensions: at the moment, although there is a recent work in the setting of Banach spaces $\Banach$ with the Radon-Nikodym property (see \cite{CBS26}), the notion of decomposability bundle always requires curve fragments to be a.e. differentiable (hence $\Banach$ has to satisfy the RNP). The notion of tangent bundle $T_\gamma\Banach$, instead, is built with vector fields of bounded divergence, which do not require any information on the ``metric" structure of the Banach space in question, but might require a more ``regular" measure (in our case, a log-concave one).

\section{The Heat semigroups associated to \texorpdfstring{$\bar{\cE}_{2,\gamma}$}{}}

Focussing in this section on the case $p=2$, in analogy to
\eqref{eq:def_bcEp}, for all $f\in L^2(\Banach,\gamma)$ we set
\begin{equation}\label{eq:def_bcE}
\bar{\cE}_{\gamma}(f):=
\inf\left\{\liminf_{h\to\infty}\cE_{2,\gamma}(f_h):\ f_h\in C^1(\Banach)\cap L^2(\Banach,\gamma),\,\,f_h\to f\,\,\text{in $L^2(\Banach,\gamma)$}\right\}.
\end{equation}

Let us connect the $L^2(\Banach,\gamma)$
semigroup $P_t$ associated to $\bar{\cE}_\gamma$ to other notions of
evolution, relying on \cite{AGS14} and \cite{AGS14_R}. First of all, the heat flow $P_t$ induced by $\bar{\cE}_\gamma$ is a (very) particular case of the theory of evolution of maximal
monotone operators, namely
$$
\frac{d}{dt}P_t f=\Delta_{\bar{\cE}_\gamma} P_t f,\quad\qquad\lim_{t\to 0^+} P_tf=f,
$$
where $\Delta_{\bar{\cE}_\gamma}$ is the infinitesimal generator of $\bar{\cE}_\gamma$ (i.e., for $f\in D({\bar\cE}_\gamma)$, $f\in D(\Delta_{\bar{\cE}_\gamma})$ and $v=\Delta_{\bar{\cE}_\gamma} f$ iff $-\int_H vg\,d\gamma=
\bar{\cE}_\gamma(f,g)$ for all $g\in D(\bar{\cE}_\gamma))$. Besides this notion, two other genuinely metric notions of gradient flow play a role,
the ${\rm EDI}$ and ${\rm EVI}$ ones, that we discuss separately, in the following
two sections.

\subsection{The Banach framework and the \texorpdfstring{${\rm EDI}$}{} gradient flow}\hfill\\
\label{sec:Banach}
{\bf The EDI gradient flow.} For a lower semicontinuous functional $\Phi:X\to\R\cup\{+\infty\}$, De Giorgi's ${\rm EDI}$ (Energy Dissipation Inequality) notion of gradient flow starting from
$x(0)\in\{\Phi<\infty\}$ is based on the
following formulation of the {\it maximal} energy dissipation rate:
\begin{equation}\label{eq:EDI}
\Phi(x(t))+\frac 12\int_0^t|x'|^2(s)+|D^-\Phi|_d^2(x(s))\,\de s\leq
\Phi(x(0))
\qquad\forall t\geq 0.
\end{equation}

Notice
that, as illustrated below in the proof, properties (i) and (ii) 
of Theorem~\ref{thm:stable} below are true
in general Banach spaces, since they use only De Giorgi's notion. 
Non-triviality in a more quantitative form in Theorem~\ref{thm:main_nondeg} is ensured by the existence of solutions in the ${\rm EVI}$ sense and the
fact that all ${\rm EVI}$ solutions are ${\rm EDI}$, even with equality in 
\eqref{eq:EDI}.

\begin{theorem}[Properties and stability of the heat semigroup]\label{thm:stable} Let $\gamma\in\Probabilities{\Banach}$ be log-concave with
$K=K(\gamma)={\rm supp\,}\gamma$ and let $\bar\cE_{\gamma}$ the
energy form in \eqref{eq:def_bcE}. Then
\begin{itemize}
\item[(i)] The $L^2(\Banach,\gamma)$ semigroup $P_t=P(\gamma)_t$ generated by $\bar{\cE}_{\gamma}$ coincides, when restricted to 
initial measures $\bar{\mu}=\bar{\rho}\gamma\in\ProbabilitiesTwo{\Banach}$ with 
$$
\bar{\rho}\in\cL:=\left\{\rho\in L^2_+(\Banach,\gamma):\ \int_\Banach\rho(x)\,\de\gamma(x)=1\right\}, 
$$ 
with the unique Energy dissipation inequality (${\rm EDI}$) Wasserstein semigroup in $\ProbabilitiesTwo{K}$ generated by $\RelativeEntropy{\cdot}{\gamma}$ according to \eqref{eq:EDI}.
\item[(ii)] $|D^-\RelativeEntropy{\cdot}{\gamma}|_{W_2}(\mu)$ is finite if and only if $\mu=\rho\gamma$ for some $\rho\in\cL$ with
$\bar{\cE}_\gamma(\sqrt{\rho})<\infty$ and
\begin{equation}\label{eq:A1_correct}
|D^-\RelativeEntropy{\cdot}{\gamma}|^2_{W_2}(\mu)=8\bar{\cE}_\gamma(\sqrt{\rho}).
\end{equation}
\item[(iii)] Let $\gamma_d\subset\Probabilities{\Banach}$ be log-concave and weakly convergent to $\gamma\in\Probabilities{\Banach}$. Assume that
$\bar\mu_d\in\ProbabilitiesTwo{\Banach}$ with ${\rm supp\,}\bar\mu_d\subseteq K(\gamma_d)$ are $W_2$-convergent to $\bar\mu\in\ProbabilitiesTwo{\Banach}$. Then
$\bar\mu\in\ProbabilitiesTwo{K(\gamma)}$ and for all $t\geq 0$ one has $P(\gamma_d)_t^*\bar\mu_d$ $W_2$-converge to $P(\gamma)^*_t\bar\mu$.
\end{itemize}
\end{theorem}

\begin{proof}
(i) and (ii). These two statements are proved in the general context of metric measure spaces $(X,d,\mu)$ 
satisfying the ${\rm CD}(K,\infty)$ condition
in Theorem~9.3 of \cite{AGS14}, 
as soon as we identify $\bar{\cE}_{2,\gamma}$ with Cheeger's
energy ${\rm Ch}_2$ considered in that paper (see Theorem~\ref{thm:general_algebra} in Appendix B for a discussion
of this identification).
The crucial property that allows to connect the $L^2(\Banach,\gamma)$ and ${\rm EDI}$ notions of evolution problem (see also Proposition~9.7 of \cite{AGS14}) is the $W_2$-lower semicontinuity
of the descending slope of $\RelativeEntropy{\cdot}{\gamma}$, which follows from the non-asymptotic representation
$$
|D^-\RelativeEntropy{\cdot}{\gamma}|_{W_2}(\mu)=\sup_{\nu\neq\mu}\frac{[\RelativeEntropy{\mu}{\gamma}-\RelativeEntropy{\nu}{\gamma}]^+}{W_2(\mu,\nu)}
$$
which easily comes, in turn, from the convexity of $\RelativeEntropy{\cdot}{\gamma}$ along (some) Wasserstein geodesics, namely the ${\rm CD}(0,\infty)$ property. 

(iii) In the case when $\Banach$ is a Hilbert space, this is fully proved in Theorem~6.1 of \cite{ASZ09}, the proof therein appeals to the ${\rm EVI}$ formulation of the gradient flow, with the universal error estimates between the time-discrete solution and the continuous one, and it makes no
reference to the closability of $\cE_{2,\gamma}$. For the case
of separable Banach spaces, see for instance \cite{GMS_15}, where 
the identification of $\bar{\cE}_{2,\gamma}$ with ${\rm Ch}$ described in 
Appendix~\ref{sec:ch} plays a role.
\end{proof}

\subsection{The Hilbertian framework, the \texorpdfstring{${\rm RCD}(0,\infty)$}{} property
and the \texorpdfstring{${\rm EVI}$}{} gradient flow}
\label{sec:Hilbert}
In this section we specialize our results to the case when $(\Banach,\|\cdot\|)$
is a separable Hilbert space $(\Hilbert,|\cdot|)$.

{\bf The ${\rm EVI}$ gradient flow.}
Still for lower semicontinuous functionals $\Phi$, a stronger metric notion of gradient flow is the ${\rm EVI}$ (Evolution Variational Inequality,
see for instance Theorem~3.5 of \cite{Mu_Sa_20} for the implication from ${\rm EVI}$ to ${\rm EDI}$, even with equality in \eqref{eq:EDI}), 
here particularized to the case $K=0$ and deeply studied in \cite{AGS} and \cite{Mu_Sa_20}:
\begin{equation}\label{eq:EVI}
\limsup_{h\to 0^+}\frac{d^2(x(t+h),y)-d^2(x(t),y)}{h}+\Phi(x(t))\leq\Phi(y)\quad\forall t>0,\,\,y\in\{\Phi<\infty\}.
\end{equation}
The initial condition $\bar x$ is prescribed asking that $x(t)\to\bar x$ as $t\to 0^+$.

This notion easily grants contractivity of solutions, while existence even in geodesic and compact metric spaces is not ensured
in general, for the strong implications that existence of ${\rm EVI}$ solutions has (in particular the geodesic convexity of $\Phi$, 
see \cite{DaneriSavare}).


In the Hilbertian context, in Section 9.4.1 of \cite{AGS} a stronger
convexity property of $\RelativeEntropy{\cdot}{\gamma}$ along {\it generalized} geodesics is proved, namely for any $\bar\mu\in\ProbabilitiesTwo{\Hilbert}$ the inequality
\eqref{eq:cd0infty} holds with
$$
\mu_t=\bigl((1-t)p^2+t p^3\bigr)_\#\pi
$$
for some $\pi\in\Probabilities{\Hilbert\times\Hilbert\times\Hilbert}$ having simple marginals $\bar\mu$, $\mu_0$ and $\mu_1$ and whose
joint marginals with respect to the first and second variable (resp. first and third variable) belongs to $\Gamma_{2,o}(\bar\mu,\mu_0)$ and 
(resp. $\Gamma_{2,o}(\bar\mu,\mu_1)$). When $\bar\mu=\mu_0$ these curves are constant-speed geodesics and we recover the ${\rm CD}(0,\infty)$ property. However, this larger class
of interpolating curves ensures, besides \eqref{eq:cd0infty}, the semiconvexity property
\begin{equation}\label{eq:semiconvexity}
W_2^2(\mu_t,\bar\mu)\leq (1-t)W_2^2(\mu_0,\bar\mu)+tW_2^2(\mu_1,\bar\mu)-t(1-t)W_2^2(\mu_0,\mu_1).
\end{equation}

These properties have been used in Chapter~4 of \cite{AGS}, in a more general context (see Assumption 4.0.1 therein), to show existence by implicit time discretization of the ${\rm EVI}$ gradient flow of $\RelativeEntropy{\cdot}{\gamma}$ starting from any $\bar\mu\in\Probabilities{\Hilbert}$ with support contained in
$K(\gamma)$ (this construction appears also in Section~4 and Section~5 of \cite{ASZ09}).
According to the theory developed a few years later in \cite{AGS14_R},
this property is precisely one of the equivalent characterizations of the class
of $RCD(0,\infty)$ metric measure spaces, in this case
$(\Hilbert,|\cdot|,\gamma)$. Another characterization, 
which refines the one originally given in \cite{AGS14_R},
has been given in \cite{sigma_finite}, and is based on the
${\rm CD}(0,\infty)$ property, together with the quadraticness of Cheeger's energy
${\rm Ch}$ (see Appendix~\ref{sec:ch} for details on ${\rm Ch}$).

We can summarize this discussion in the following proposition.

\begin{proposition} \label{eRCD} If $\gamma\in\Probabilities{\Hilbert}$ is log-concave, any 
$\bar\mu\in\Probabilities{K(\gamma)}$ is the starting point of a ${\rm EVI}$ gradient flow of $\RelativeEntropy{\cdot}{\gamma}$
starting from $\bar\mu$. In particular, according to Theorem~5.1 of \cite{AGS14_R}, the metric measure space $(\Hilbert,|\cdot|,\gamma)$ is ${\rm RCD}(0,\infty)$.
\end{proposition}

%
%
%
%

In the following theorem we summarize several regularity properties
of the gradient flow of $\RelativeEntropy{\cdot}{\gamma}$, collected 
from \cite{AGS14_R} and eventually refined in \cite{AGS15} (see
in particular Theorem~3.17 and Corollary 3.18 therein).

\begin{theorem}[The gradient flow of $\bar{\cE}_{2,\gamma}$]\label{thm:main_nondeg}
Let $\gamma$, $K=K(\gamma)$, $\bar{\cE}=\bar{\cE}_{2,\gamma}$ as in Theorem~\ref{thm:stable} and let $d_{\bar{\cE}}:\Hilbert\times\Hilbert\to [0,\infty]$ be defined by
\begin{equation}\label{eq:intrinsic_dist}
d_{\bar{\cE}}(x,y):=\sup\left\{|f(x)-f(y)|:\ f\in C_b(\Hilbert),\,\,\Gamma(f)\leq 1\,\,\text{$\gamma$-a.e.}\right\},
\end{equation}
where $\Gamma$ is the carr\'e du champ associated to $\bar{\cE}$
as in \eqref{eq:carre} of Appendix~\ref{sec:ch}. Then: 
\begin{itemize}
\item[(i)] The ${\rm EVI}$ Wasserstein semigroup $P(\gamma)_t^*=P_t^*:\ProbabilitiesTwo{K}\to\ProbabilitiesTwo{K}$ generated by $\RelativeEntropy{\cdot}{\gamma}$
is $W_2$-contractive, satisfies the regularization property
\begin{equation}
\RelativeEntropy{P_t^*\mu}{\gamma}\leq\inf_{\nu\in\Probabilities{K}}\left\{\RelativeEntropy{\nu}{\gamma}+\frac{1}{2t}W_2^2(\nu,\mu)<\infty\right\}
\quad\forall t>0
\end{equation}
implying that $P_t^*\mu\ll\gamma$ for $t>0$ and $\mu\in\ProbabilitiesTwo{K}$, and
provides a pointwise version $\tilde{P}_t$ of $P_t$ on the invariant subspace $L^\infty(\Hilbert,\gamma)$ via the formula
\begin{equation}\label{eq:good_dual}
\tilde{P}_tf(x):=\int_\Hilbert f\,\de P_t^*\delta_x,\qquad x\in K
\end{equation}
which also motivates the notation $P_t^*$.
\item[(ii)] One has
\begin{equation}\label{eq:contra1}
|D\tilde{P}_tf|^2_d\leq\tilde{P}_t\Gamma f\qquad\text{pointwise in $K$, for all $t>0$ and $f\in L^2(\Hilbert,\gamma)$}
\end{equation}
and even
\begin{equation}\label{eq:contra2}
|D\tilde{P}_tf|_d^2=\Gamma\tilde{P}_t f=\Gamma P_t f\quad\text{$\gamma$-a.e. in $\Hilbert$, for all $t>0$ and $f\in L^2(\Hilbert,\gamma)$.}
\end{equation}
As a consequence, any $f\in D(\bar{\cE})$ with $\Gamma f\leq 1$ has a $1$-Lipschitz representative $\tilde{f}$ and
$$d_{\bar{\cE}}(x,y)=|x-y| \qquad\text{for all $(x,y)\in K(\gamma)\times K(\gamma)$}.$$
\end{itemize}
\end{theorem}

\appendix
\section{Displacement convexity along optimal plans for convex costs}
\label{sec:displacement}

In this section we fix a convex function $F:[0,\infty)\to\R$
satisfying McCann's DC$_\infty$ condition:
\begin{equation}
    \label{eq:DC}
    \text{the map}\quad
    s\mapsto 
    \hat F(s)=\mathrm e^sF(\mathrm e^{-s})
    \quad\text{is convex and nonincreasing in }
    [0,\infty).
\end{equation}
We are mainly interested in the cases
$F(s):= s\ln s$ and $F(s):=\frac 1p s^p$, $p>1.$

We fix a proper convex l.s.c.~function 
$V:\R^d\to(-\infty,\infty]$ such that 
$\gamma:=\mathrm e^{-V}\Leb d\in\Probabilities{\R^d}$. In particular 
$D:=\{x\in \R^d:\ V(x)<\infty\}$ is convex with  nonempty interior and its boundary is $\Leb d$-negligible.
For every $\mu\ll\gamma$ we set
\begin{equation}
    \label{eq:Csiszar}
    \mathscr F(\mu|\gamma):=
    \int_{\R^d}F\Big(\frac {{\mathrm d}\mu}{\mathrm d\gamma}\Big)\,\de\gamma.
\end{equation}
We also introduce a convex cost function
$c:\R^d\times \R^d\to \R$
of the form 
\begin{equation}
    \label{eq:h}
    c(x,y):=h(x-y)
    \quad\text{for}\quad 
    h\in \mathrm C^2(\R^d),\quad 
    0<a\, \mathrm {I}\le \mathrm D^2h(v)
    \le a^{-1}\,\mathrm {I}
    \quad \text{for every }v\in \R^d.
\end{equation}

\begin{proposition} \label{prop:app1}
Let $\gamma:=\mathrm e^{-V}\Leb d$
be a non-degenerate measure induced by a convex potential $V$ and let 
$\mu_i=\varrho_i\gamma\in \Probabilitiesp{2}{\R^d}$, $i=0,\,1$.

Then, there exists a unique $\ppi
=(\boldsymbol i,\boldsymbol r)_\sharp \mu_0\in \Gamma_{p,o}(\mu_0,\mu_1)$
induced by the cost $c$ of \eqref{eq:h}. In addition, its displacement interpolation measures
$\mu_t:=((1-t)\boldsymbol i+t \boldsymbol r)_\sharp \mu_0$
are absolutely continuous w.r.t.~$\gamma$ and 
\begin{equation}\label{eq:333}
\mathscr F(\mu_t|\gamma)
\le (1-t)\mathscr F(\mu_0|\gamma)+
t\mathscr F(\mu_1|\gamma).
\end{equation}
Moreover 
\begin{equation}\label{eq:33}
\mu_t\le M_0^{1-t}\cdot M_1^t\,\,\,\,\forall t\in [0,1]\quad\text{whenever
$\mu_0\leq M_0\gamma$, $\mu_1\leq M_1\gamma$.}
\end{equation}
\end{proposition}
\begin{proof}
Let us first notice that the Legendre transform $h^*$ of  $h$ satisfies the same bounds in
\eqref{eq:h}. We can then apply Theorems  6.2.4 and 6.2.7 of \cite{AGS} to find 
a $c$-concave (and thus semi-concave) potential $\varphi$ 
and a Borel set $D_0\subset D$ with $\mu_0(\R^d\setminus D_0)$ 
such that $\varphi$ is differentiable in $D_0$ and the unique optimal coupling $\ppi$ 
is concentrated on the graph of the map 
\begin{displaymath}
        \rr(x)=\ii(x)-\nabla h^*(\nabla\varphi(x))
        \quad\text{for }x\in D_0.
\end{displaymath}
Since also the optimal coupling between $\mu_1$ and $\mu_0$ is induced
by a map $\ss$, from $\ss\circ\rr=\boldsymbol i$ $\mu_0$-a.e. we obtain
that, possibly reducing $D_0$, we can also suppose that $\rr$ is injective in $D_0$, it is approximately differentiable 
and the approximate gradient $\tilde\nabla\rr$ is diagonalizable with positive eigenvalues $(\lambda_i)_{i=1}^d$,
and $\varrho_0>0$ at every $x\in D_0$. 

For every $x\in D_0$ we set $\rr_t(x):=(1-t)x+t\rr(x)$ and we have
$$
J_t(x):=\det \tilde\nabla \rr_t(x)=\Product_{i=1}^d \big((1-t)+t\lambda_i(x)\big)>0
$$
with $\ln J_t(x)=\sum_{i=1}^d \ln\big((1-t)+t\lambda_i(x)\big)$  concave w.r.t.~$t\in [0,1]$.

Let us check that $\rr_t$ is also injective for $t\in (0,1)$. In fact, if $\rr_t(x)=\rr_t(x')$ for $x,\,x'\in D(\rr)$, by setting
    $z:=\rr(x)-x,\ z':=\rr(x')-x'$ we have
    $x+tz=x'+tz'$ and then
    $$
    \begin{cases} 
    \rr(x')-x=x'+z'-x= t(z-z')+z'=(1-t)z'+tz,\cr\cr
    \rr(x)-x'=x+z-x'=t(z'-z)+z=(1-t)z+tz',
    \end{cases}
    $$
so that $c$-cyclical monotonicity yields
\begin{displaymath}
h(z)+h(z') \le h(\rr(x')-x)+h(\rr(x)-x')
= h((1-t)z'+tz)+h((1-t)z+tz').
\end{displaymath}
The strict convexity of $h$ thus yields $z=z'$ and therefore $x=x'$.

By the change of variables formula for injective and approximately differentiable maps, see Section~5.5 of \cite{AGS}, we deduce that 
$\mu_t=\sigma_t\Leb d$ with $\sigma_t(\rr_t(x))J_t(x)=\varrho_0(x)\mathrm e^{-V(x)}$.
Since $x,\,\rr(x)\in D$ for $x\in D_0$, we deduce that 
$\rr_t(x)\in D$ as well, so that $\mu_t=\varrho_t(x)\gamma$ with 
$$
\varrho_t(\rr_t(x)) J_t(x)\mathrm e^{-V(\rr_t(x))}=\varrho_0(x)\mathrm e^{-V(x)}.
$$
From the identity $-\ln \varrho_t(\rr_t(x))=\ln J_t(x)-\ln \varrho_0(x)+ V(x)-V(\rr_t(x))$ it follows that 
    \begin{align*}
        \mathscr F(\mu_t|\gamma)&=
        \int_{\varrho_t>0}
        F(\varrho_t(x))
        \mathrm e^{-V(x)}\,\mathrm d x=
        \int_{\varrho_t>0}
        F(\varrho_t(x))
        \varrho_t^{-1}(x)
        \,\de \mu_t(x)
        \\&=
        \int_{D_0}
        F\big(\varrho_t(\rr_t(x))\big)
        \varrho_t^{-1}(\rr_t(x))
        \,\de \mu_0(x)
        \\&=\int_{D_0}\hat F\big(\ln J_t(x)-\ln \varrho_0(x)+V(x)-V(\rr_t(x)\big)\,\de \mu_0(x).
    \end{align*}
    Since for every $x\in D_0$  the argument of $\hat F$ is concave w.r.t.~$t$ and $\hat F$ is convex and nonincreasing, we deduce
    that the integrand (and hence the integral) is convex w.r.t~$t$.

    Finally, assuming that $\mu_i\le M_i\gamma$, 
    for every $x\in D_0$, 
    we easily get
    \begin{align*}
        \ln \varrho_t(\rr_t(x))&=
    \ln \varrho_0(x)-\ln J_t(x)+
    V(\rr_t(x))-
    V(x)
    \\&\le  \ln \varrho_0(x)-t\ln J_1(x)
    -tV(x)+tV(\rr(x))
    \\&=
    (1-t)\ln \varrho_0(x)+t\ln\varrho_1(x)
    \\&\le (1-t)\ln M_0+ t\ln M_1.
    \end{align*}

Finally, the assumption on boundedness of supports can be easily removed using general compactness properties of couplings, as well as stability of optimal couplings, see for instance Proposition~7.1.3 of \cite{AGS}.
\end{proof}

\begin{remark}[$p$-power cost functions induced by the $\ell_\infty$ norm]\label{rem:pth}
{\rm In the proof of Theorem~\ref{thm:CDp-Banach}
we are going to apply Proposition~\ref{prop:app1} with the cost function $c_p(x,y)=\|x-y\|^p$ with $p\geq 1$, $\|\cdot\|$ the
$\ell_\infty$ norm and with $\mu_i\in\Probabilitiesp{p}{\R^d}$. 
This cost does not fit into \eqref{eq:h}, and in this case the
relevant information for the proof of Theorem~\ref{thm:CDp-Banach}
is that there exists $\ppi\in\Gamma_{p,o}(\mu_0,\mu_1)$ whose interpolated measures $\mu_t$
satisfy \eqref{eq:333} and \eqref{eq:33}.

In order to obtain the existence of $\ppi$ with these properties we can
invoke once more the stability properties of optimal couplings (based on the fact that optimality is equivalent to having $c$-cyclically monotone supports), to approximate first locally uniformly $c_p$ by costs satisfying \eqref{eq:h} when the marginals are compactly supported, and then approximating the marginals.}
\end{remark}

\section{The class of Zaj\'\i\v cek-Preiss null sets and the Rademacher theorem}\label{sec:Preiss}

We provide a different proof of 
Theorem \ref{thm:Rademacher},
based on a finer description of 
the differentiability set of a Lipschitz function obtained in \cite{PZ01}.

Let us first recall a class of ``negligible'' Borel sets, strongly related to the notion of Aronszajn \cite{Aronszajn76}, introduced in \cite{PZ01}:
\begin{definition}
  \label{def:PZ}
  For every $v\in \Banach\setminus \{0\}$ and $\varepsilon>0$
  we call $\mathcal A^*(v,\varepsilon)$
  the class of Borel sets $B\subseteq{} \Banach$ such that
  $B\cap \{a+tv':\ t\in\R\}$ is $\mathscr H^1$-negligible
  for every $a\in\Banach$ and every $v'\in B_\varepsilon(v)$.\\
  Accordingly, 
  $\mathcal A^*(v)$ is the class of Borel sets $B$ that admit a
  decomposition
  $B=\bigcup_{k=1}^\infty B_k$ with $B_k\in \mathcal
  A^*(v,\varepsilon_k)$ for some $\varepsilon_k>0$.

  Finally, $\mathcal A^*$ is the class of Borel sets $B\subseteq\Banach$
  that can be written, for every complete sequence $(v_n)\subseteq\Banach$,
  as $B=\bigcup_{n=1}^\infty B_n$ with $B_n\in \mathcal A^*(v_n)$.
\end{definition}

We now quote one of the main result of \cite{PZ01} 
(which in fact also covers the case of maps with values in a Banach space satisfying the Radon-Nikodym property):
\begin{theorem}[\cite{PZ01}, Theorem 12]
\label{thm:PZ}
  Let $f$ be a real-valued Lipschitz mapping 
  defined on an open subset $G$ of a separable
Banach space $\Banach$. Then
$f$ is Gateaux differentiable at all points of $G$ except those belonging to a set in the class
$\mathcal A^*$.
\end{theorem}

Combining Theorem~\ref{thm:PZ}
and the next result (whose proof uses once more Theorem~\ref{thm:CDp-Banach} and Theorem~\ref{thm:tangent_cone}), we obtain
an alternative proof of Theorem~\ref{thm:Rademacher}. 
\begin{theorem}
    \label{thm:PZ-are-negligible}
    If $\gamma$ is a non-degenerate log-concave measure in a Banach space $(\Banach,\|\cdot\|)$, then any set in the class
    $\mathcal A^*$ is $\gamma$-negligible.
\end{theorem}
\begin{proof}
  By Theorem~\ref{thm:tangent_cone} 
  we can find a Borel subset $K_0(\gamma)
  \subseteq K(\gamma)$ of full
  $\gamma$-measure such that 
  \begin{equation}
      \label{eq:selection}
      C(x)\cap -C(x)\quad\text{is a vector space dense in $\Banach$ for every $x\in K_0(\gamma).$}
  \end{equation}  
  We argue by contradiction, assuming that there exists
  a Borel set $D$ in the class $\mathcal A^*$ with
  $\gamma(D)>0$.
  
  We take a sequence $v_n$ dense 
  in $\Banach$;
  by the very definition of the class $\mathcal A^*$, we can decompose
  $D$ as a countable union $D=\bigcup_{n,k=1}^\infty D_{n,k}$ with $D_{n,k}\in
  \mathcal A^*(v_n,\varepsilon_{n,k})$ 
  for some $\varepsilon_{n,k}>0$, 
  so that there exist $n,k\in \N$
  such that $\gamma(D_{n,k})>0$.

  We can then find $x_0\in D_{n,k}\cap K_0(\gamma)$
  such that 
  $\gamma(D_{n,k}\cap B_r(x_0))>0$ for every $r>0$.
  Thanks to \eqref{eq:selection}
  we can 
  also find 
  $y_0\in K(\gamma)$ and 
  $t_0>0$ such that
  \begin{displaymath}
      \left\|\frac{y_0-x_0}{t_0}-v_n\right\|
      <\frac 13 \varepsilon_{n,k}.
  \end{displaymath}
  Since $y_0\in K(\gamma)$ 
  we have $\gamma(B_r(y_0))>0$ for
  every $r>0$.
  Setting $v_0:= 
  t_0^{-1}(y_0-x_0)$ and choosing $r<t_0\varepsilon_{n,k}/3$,
  for every $(x,y)\in B_r(x_0)\times B_r(y_0)$ we get
  \begin{gather*}
    y-x=y-y_0-(x-x_0)+t_0 v_0=t_0v',
    \quad\text{for $v'\in \Banach$ satisfying}
    \\
    \|v'-v_n\|
    \le 
    \|v'-v_0\|+\|v_0-v_n\|
    <\frac{2r}{t_0}+\frac 13 \varepsilon_{n,k}<\varepsilon_{n,k}.
  \end{gather*}  
  We then argue as in the proof of Theorem \ref{thm:tangent_cone},
  choosing thanks to Theorem~\ref{thm:CDp-Banach} an optimal geodesic plan $\mmu$
  between 
  the probability measures $\mu_0:= Z_0 \nchi_{D_{n,k}\cap B_r(x_0)} \gamma$
  and $\mu_1:=Z_1\nchi_{B_r(y_0)}\gamma$, with $\mu_t=(e_t)_\sharp
  \mmu=\rho_t\gamma$ satisfying $\rho_t\le Z:=\max(Z_0,Z_1)$.
  For $\mmu$-a.e.~$\eta$ we have
  $\eta(t)=x+t(y-x)$ with $x\in B_r(x_0)$ and $y\in B_r(y_0)$;
  the previous estimate
  of $v'=(y-x)/t_0$
  and the fact that 
  $D_{n,k}\in \mathcal A^*(v_n,\varepsilon_{n,k})$ yield
  \begin{displaymath}
    \Leb{1}\bigl(\{t\in \R: \eta(t)\in D_{n,k}\}\bigr)=0.
  \end{displaymath}
  It follows that $\bar\mmu(D_{n,k})=0$ and therefore
  $\mu_t(D_{n,k})=0$ for $\Leb 1$-a.e.~$t\in (0,1)$.
  The narrow continuity 
  of $t\mapsto \mu_t $ and the uniform $L^\infty$
  bounds
  on the density $\rho_t$ yield $\mu_t(D_{n,k})\to \mu_0(D_{n,k})$ as
  $t\downarrow0$, so that $\gamma(D_{n,k}\cap B_r(x_0))=0$, a contradiction.
  \end{proof}

\section{Cheeger energy and density of \texorpdfstring{$C^1$}{} cylindrical functions}\label{sec:ch}

Let us recall that if $\eta:[a,b]\to X$ is an absolutely continuous map
with values in a metric space $(X,d)$, its metric derivative $|\dot\eta|$, defined by
$$
|\dot\eta|(t):=\lim_{h\to 0}\frac{d(\eta(t+h),\eta(t))}{|h|}
$$
exists for $\Leb{1}$-a.e. $t\in (a,b)$ and it is the minimal (up to $\Leb{1}$-negligible sets) function $g$ satisfying
$d(\eta(s_1),\eta(s_2))\leq\int_{s_1}^{s_2}g(t)\,\de t$ for $a\leq s_1\leq s_2\leq b$ (see for instance Theorem~1.1.2 of \cite{AGS}). 

We say that a Borel function $g:X\to [0,+\infty]$ is an upper gradient of $f:X\to\R$ if
$$
|f(\eta(b))-f(\eta(a))|\leq\int_\eta g:=\int_a^b g(\eta(t))|\dot\eta|(t)\,\de t<\infty
$$
for any absolutely continuous curve $\eta:[a,b]\to X$. It is not difficult to show that, for Lipschitz functions, the descending slope
$|D^-f|_d$ in \eqref{def:dslope}
(and then $|Df|_d$ in \eqref{def:slope}) is an upper gradient, see for
instance Theorem 1.2.5 of \cite{AGS}.

In a metric measure space $(X,d,\mu)$, for $p\in (1,\infty)$
and
$f\in L^p(X,\mu)$, we may define the so-called Cheeger energy 
\begin{equation}\label{eq:barcE_equiv}
{\rm Ch}_p(f):=\frac 1p\inf\left\{\liminf_{h\to\infty}\int_X|D f_h|_d^p\,\de\mu:\ f_h\in {\rm Lip}_b(X),\,\,f_h\to f\,\,\text{in $L^p(X,\mu)$}\right\},
\end{equation}
where $|Df|_d$ is the metric slope of \eqref{def:slope}.
The actual definition in \cite{Cheeger} involves the larger 
class of pairs $(f,g)$ with $g$ upper gradient of $f$ (larger because $|Df|_d$ is an upper gradient of $f$, for $f$ Lipschitz). But, the
one in \eqref{eq:barcE_equiv} is the (a priori) larger energy consistently
used in \cite{AGS14,AGS14_R}. 

In connection with this approximation one can analyze the so-called relaxed gradients associated with this approximation, namely functions $g\in L^p(X,\mu)$
which are weak limits in $L^p(X,\mu)$ of $|Df_h|_d$ and, among them, single out the one with minimal $L^p$ norm, denoted by 
$|Df|_*$. An application of Mazur's lemma then shows that
\begin{equation}\label{eq:|Df|_{*}}
\lim_{h\to\infty}|Df_h|_d=|Df|_*\quad
\text{in $L^p(X,\mu)$, for some sequence $(f_h)\subseteq{\rm Lip}_b(X)$.}
\end{equation}

From now on we consider for simplicity only the case $p=2$.
For the metric measure space $(\Banach,\|\cdot\|,\gamma)$ we are going to compare ${\rm Ch}_2$ with the relaxation in \eqref{eq:def_bcE}, actually even when the relaxation procedure in \eqref{eq:def_bcE} is restricted to the smaller class of $C^1$ cylindrical functions. To this aim, let us consider the unital algebra $\Cylsb{\Banach}$ of $C^1$ and bounded cylindrical functions. 

The following theorem is essentially taken from \cite{FSS23},
but we provide hints about the proof.


\begin{theorem}\label{thm:general_algebra}
Let $(\Banach,\|\cdot\|)$ be a separable Banach space and
$\gamma\in\Probabilities{\Banach}$.
The functionals ${\rm Ch}_2$ in \eqref{eq:barcE_equiv} for the metric
measure space $(\Banach,\|\cdot\|,\gamma)$ and $\bar{\cE}_{2,\gamma}$ in \eqref{eq:def_bcE} coincide on $L^2(\Banach,\gamma)$, and even
$$
\bar{\cE}_{2,\gamma}(f)=
\inf\left\{\liminf_{h\to\infty}\cE_{2,\gamma}(f_h):\ f_h\in
\Cylsb{\Banach},\,\,f_h\to f\,\,\text{in $L^2(\Banach,\gamma)$}\right\}.
$$
In particular, if $(\Banach,\|\cdot\|)$ is a Hilbert space,
$\bar{\cE}_{2,\gamma}$ is a local, regular Dirichlet form representable by 
\begin{equation}\label{eq:carre}
\bar{\cE}(f)=\int_\Banach \Gamma f\,d\gamma\qquad\forall f\in D(\bar{\cE}_{2,\gamma}),
\end{equation}
with $\Gamma:D(\bar{\cE}_{2,\gamma})\times D(\bar{\cE}_{2,\gamma})\to L^1(\Banach,\gamma)$ bilinear form such that $\Gamma f=|Df|_*^2$.
\end{theorem}
\begin{proof} As we observed, the inequality ${\rm Ch}_2\leq\bar{\cE}_{2,\gamma}$ is clear, since $|Df|_d(x)=\|Df(x)\|_*$ for $f\in C^1(\Banach)$. 


In more general terms, given a dense unital algebra $\mathcal A\subseteq {\rm Lip}_b(\Banach)$ one can define, in analogy with ${\rm Ch}_2$, the functional
$$
{\rm Ch}_{2,\mathcal A}(f):=\frac 12\inf\left\{\liminf_{h\to\infty}
\int_\Banach|D f_h|_d^2\,\de\gamma:\ f_h\in\mathcal A,\,\,f_h\to f\,\,\text{in $L^2(\Banach,\gamma)$}\right\}
$$
which is, a priori, larger than ${\rm Ch}_2$ and coincides with $\bar{\cE}_{2,\gamma}$ if we choose $\mathcal A=\Cylsb{H}$.
Then, even in this case one can analyze the so-called $\mathcal A$-relaxed gradients associated with this approximation, namely functions $g\in L^2(\Banach,\gamma)$
which are weak limits in $L^2(\Banach,\gamma)$ of $|Df_h|_d$ and, among them, single out the one with minimal $L^2$ norm, denoted by $|Df|_{*,{\mathcal A}}$.
The minimality of $|Df|_{*,{\mathcal A}}$ grants calculus rules, locality properties and the pointwise minimality condition
$$
|Df|_{*,{\mathcal A}}\leq g
\quad\text{$\gamma$-a.e. in $\Banach$, for every $\mathcal A$-relaxed upper gradient $g$ of $f$.}
$$

If $Q_t f$ is the Hopf-Lax semigroup, by a refined analysis of $\frac{d}{dt}Q_t f$ (first performed in Section~3 and Lemma~6.1 
of \cite{AGS14} for $\mathcal A={\rm Lip}_b(X)$, then
in Theorem~B1 of \cite{A_Stra_Trevisan} for $\mathcal A$ equal to the algebra generated by the truncated distance functions), it has been proved
in Theorem~2.13 of \cite{FSS23} that a necessary and sufficient condition for the validity of the inequality ${\rm Ch}_{2,\mathcal{A}}={\rm Ch}_2$ is that any
truncated distance function $f(x)=
\|x-x_0\|\land k$ 
(here $y\land k=\min(y,k)$) 
satisfies
\begin{equation}
    \label{eq:to-prove}
|Df|_{*,{\mathcal A}}\leq 1\qquad\text{$\gamma$-a.e. in $\Banach$.}
\end{equation}
This property clearly holds if there exist $f_h\in\mathcal A$ convergent to $f$ in $L^p(\Banach,\gamma)$ satisfying
$|Df_h|_d\leq 1$. In our setting, with $\mathcal A=\Cylsb{\Banach}$ and $\mu=\gamma$, we can use the representation
$$f(x)=\sup_{n\in \N} f_n(x)
=\lim_{N\uparrow\infty}
\sup_{1\le n\le N}f_n(x)\quad\text{with}\quad
f_n(x):=|\pi_n(x-x_0)|\land k $$
for a suitable countable family of linear
functionals $\pi_n$ in the dual unit ball of $\Banach^*$.

By approximating the 
function $y\mapsto |y|\land k$
by a pointwise convergent sequence of 
$1$-Lipschitz $C^1$ real maps taking values in $[0,k]$, we can immediately obtain
$|Df_n|_{*,\mathcal A}\le 1.$
By the general properties of the relaxed gradient
$|D \cdot|_{*,\mathcal A}$ with respect to the 
maximum of a finite collection of functions we get
$|D(\max\limits_{1\le n\le N}f_n)|_{*,\mathcal A}\le 1$ for every $N\in \N$. We eventually pass to the limit as $N\to +\infty$ to recover
\eqref{eq:to-prove}.

Different proofs of this approximation by $C^1$ cylindrical functions, relying on the sufficient condition
$$
d(x,y)=\sup\left\{|f(x)-f(y)|:\ f\in\mathcal A,\,\, |Df|_d\leq 1\right\}
$$
can also be found in Theorem~11.7 of \cite{Sav22} and Corollary 3.4 of \cite{Pasqualetto_Rajala}.
\end{proof}

\bibliographystyle{siam}
\bibliography{biblio}

\end{document}